\documentclass[11pt,reqno]{article}
\usepackage{amsmath,amssymb,amsthm,amsfonts,mathrsfs,bm}
\usepackage[margin=1in]{geometry}
\usepackage{hyperref}

\newcommand{\T}{\mathbb{T}}
\newcommand{\R}{\mathbb{R}}
\newcommand{\eps}{\varepsilon}
\newcommand{\pt}{\partial}
\newcommand{\Qz}{Q_0}
\newcommand{\U}{\mathcal U}
\newcommand{\Tt}{\mathcal T}
\newcommand{\Z}{\mathcal Z}
\newcommand{\cstar}{c_{\ast}}
\newcommand{\Sv}{\Sigma_{\mathrm v}}
\newcommand{\Sf}{\Sigma_{\mathrm f}}
\newcommand{\Sg}{\Sigma_{\mathrm g}}
\DeclareMathOperator{\Real}{Re}

\theoremstyle{plain}
\newtheorem{thm}{Theorem}[section]
\newtheorem{prop}[thm]{Proposition}
\newtheorem{lem}[thm]{Lemma}
\newtheorem{cor}[thm]{Corollary}
\theoremstyle{remark}
\newtheorem{rmk}[thm]{Remark}

\title{Global $H^2$ stability of hydrostatic equilibrium for the Boussinesq
system on $\T^2$ with horizontal viscosity and vertical thermal diffusion}

\author{
	Siyu Gao\footnote{Department of Mathematics, University of North Texas, Denton, TX 76203. Email: siyugao@my.unt.edu}
	\and
	Jiahong Wu\footnote{Department of Mathematics, University of Notre Dame,
		Notre Dame, IN 46556. Email: jwu29@nd.edu}
	\and
	Xiaoming Zheng\footnote{Department of Mathematics, Central Michigan University,
		Mount Pleasant, MI 48858. Email: zheng1x@cmich.edu}
}
\date{}

\begin{document}
\maketitle

\begin{abstract}
We prove uniform global $H^2$ stability of the hydrostatic equilibrium for the
two-dimensional Boussinesq system on the periodic box $\T^2$ when the velocity is
damped only by horizontal viscosity and the temperature only by vertical thermal
diffusion.  For small $H^2$ data the solution is global, remains uniformly of the
size of the data, and satisfies the dissipation integrals
$\int_0^\infty(\nu\|\pt_1u\|_{H^2}^2+\eta\|\pt_2\theta\|_{H^2}^2
+\|\pt_1\Qz\theta\|_{L^2}^2)\,dt<\infty$, where $\Qz$ is the vertical average.  In
particular the undissipated flat temperature acquires an integrable horizontal
derivative.  The analogous result on the strip $\T\times\R$ is due to
Adhikari, Ben Said, Pandey and Wu.  Their energy method, however, does not transfer to the box, where the
bounded-interval Sobolev inequality invalidates the transfer estimate.  The proof
here rests on two mechanisms special to $\T^2$: an exact null structure
of the flat Fourier sector ($\widehat{u_1}(k_1,0)=0$), which annihilates the
flat--flat interactions, and a mode-wise hypocoercive cross term that
transfers the surviving horizontal viscosity of the flat velocity into an
effective damping of the flat temperature.  These are combined into a single
coercive energy whose differential inequality closes by small-data absorption.
\end{abstract}

\section{Introduction}
\label{sec:intro}

On the periodic box $\T^2=[0,2\pi]^2$ we consider the perturbation of the
hydrostatic equilibrium of the two-dimensional Boussinesq system with
{anisotropic, partial} dissipation,
\begin{equation}\label{eq:NSintro}
\pt_t u+u\cdot\nabla u=-\nabla p+\nu\pt_{11}u+\theta e_2,\qquad
\pt_t\theta+u\cdot\nabla\theta+u_2=\eta\pt_{22}\theta,\qquad \nabla\cdot u=0,
\end{equation}
where $u=(u_1,u_2)$ is the velocity perturbation, $\theta$ the temperature
perturbation, and $\nu,\eta>0$.  Such partially dissipative
Boussinesq systems arise as models of buoyancy-driven, strongly stratified
fluids \cite{Ped,Majda03}.  The linear terms $\theta e_2$ and $u_2$ in
\eqref{eq:NSintro} record the perturbation of a linearly stratified
equilibrium temperature, as in \cite{Doe,TWZZ}.  The interplay between the
incomplete dissipation and the buoyancy coupling has driven a large body of
work.  On the global regularity side, the fully viscous case
is classical \cite{Chae,HL}, and global regularity persists under a variety of
anisotropic or partial dissipation mechanisms
\cite{CW,LT,LLT,DP,HKR}. For vertical viscosity together with vertical thermal
diffusion the problem remains open, and only conditional criteria are known
\cite{ACW10,ACW11}.  A distinct line of work concerns the
{nonlinear stability of the hydrostatic equilibrium} $u\equiv0$, $\theta$ affine
in $x_2$: even with only partial dissipation, small perturbations remain global and
decay, the dissipation being effectively enhanced by the buoyancy coupling
\cite{Doe,TWZZ,JLWW,BPW,LWZ,DWXZ}.  On the strip $\Omega=\T\times\R$, Adhikari, Ben
Said, Pandey and Wu \cite{ABPW} proved global $H^2$ stability for exactly the
dissipation structure of \eqref{eq:NSintro}---horizontal velocity viscosity and
vertical thermal diffusion.  The present paper establishes the analogous theorem on
the box $\T^2$, where, as explained below, their energy method does not transfer.

Throughout, the initial data is denoted $(u_0,\theta_0)$, with components
$u_0=(u_{1,0},u_{2,0})$.  For $f\in L^2(\T^2)$, its horizontal mean and
horizontal oscillation are
\begin{equation}\label{eq:hmean}
\bar f(x_2):=\frac{1}{2\pi}\int_0^{2\pi}f(x_1,x_2)\,dx_1,
\qquad
\tilde f:=f-\bar f,
\end{equation}
and its vertical mean and vertical remainder are
\begin{equation}\label{eq:vmean}
\Qz f(x_1):=\frac{1}{2\pi}\int_0^{2\pi}f(x_1,x_2)\,dx_2,
\qquad
f^\perp:=f-\Qz f.
\end{equation}
We call $\Qz f$ the \emph{flat part} of $f$, and we call a function
\emph{flat} if it equals its flat part, that is, if it is independent of
$x_2$.

\begin{thm}[Main theorem]\label{thm:main}
There is $\eps_0=\eps_0(\nu,\eta)>0$ such that if $(u_0,\theta_0)\in H^2(\T^2)$
with
\[
\nabla\cdot u_0=0,\qquad
\int_{\T^2}\theta_0\,dx=\int_{\T^2}u_{2,0}\,dx=\int_{\T^2}u_{1,0}\,dx=0,
\qquad
\|(u_0,\theta_0)\|_{H^2}\le\eps_0,
\]
then \eqref{eq:NSintro} has a global solution, unique in the class
\begin{equation}\label{eq:class}
(u,\theta)\in L^\infty(0,\infty;H^2)\cap\bigcap_{s<2}C\big([0,\infty);H^s\big),
\qquad
\pt_t(u,\theta)\in L^\infty(0,\infty;L^2),
\end{equation}
and
\begin{gather}
\sup_{t\ge0}\|(u,\theta)(t)\|_{H^2}\le C_0\|(u_0,\theta_0)\|_{H^2},\tag{V0}\label{eq:V0}\\
\int_0^\infty\!\big(\nu\|\pt_1u\|_{H^2}^2+\eta\|\pt_2\theta\|_{H^2}^2\big)\,dt
\le C\|(u_0,\theta_0)\|_{H^2}^2 ,\tag{V1}\label{eq:V1}\\
\int_0^\infty\|\pt_1\Qz\theta\|_{L^2}^2\,dt\le C\|(u_0,\theta_0)\|_{H^2}^2 .\tag{V2}\label{eq:V2}
\end{gather}
Here $C_0$ is an absolute constant, admissibly $C_0=8$
(Proposition~\ref{prop:coer}), so the uniform bound \eqref{eq:V0} is independent of both viscosities, while
in \eqref{eq:V1}--\eqref{eq:V2} the constant depends on $\nu$ alone. One may
take
\[
C=\frac{64(2+\nu)}{\min\{1,\nu^2\}}\,.
\]
The viscosity $\eta$ enters only
through the smallness threshold $\eps_0$.
\end{thm}

\begin{rmk}[Galilean normalization]\label{rmk:galilean}
The hypothesis $\int_{\T^2}u_{1,0}\,dx=0$ entails no loss of generality.  It is a
choice of inertial reference frame.  Integrating the first component of the
velocity equation in \eqref{eq:NSintro} over $\T^2$ shows that the mean
$c_0:=\frac1{4\pi^2}\int_{\T^2}u_1\,dx$ is conserved in time (every term
integrates to zero by periodicity and incompressibility).  Let now $(u_0,\theta_0)$ be data satisfying all the hypotheses of
Theorem~\ref{thm:main} except that $c_0\ne0$, and set $v_0:=u_0-c_0e_1$, so
that $\int_{\T^2}v_{1,0}=0$ while $\int_{\T^2}v_{2,0}=\int_{\T^2}\theta_0=0$
are unaffected.  If $\|(v_0,\theta_0)\|_{H^2}\le\eps_0$, Theorem~\ref{thm:main}
produces a solution $(v,\Theta,\pi)$ with data $(v_0,\theta_0)$, and the fields
observed from the frame translating with horizontal velocity $c_0$,
\[
u(x,t):=v(x_1-c_0t,\,x_2,\,t)+c_0e_1,\qquad
\theta(x,t):=\Theta(x_1-c_0t,\,x_2,\,t),\qquad
p(x,t):=\pi(x_1-c_0t,\,x_2,\,t),
\]
solve \eqref{eq:NSintro} with data $(u_0,\theta_0)$: the boost adds
$-c_0\pt_1$ to each material derivative and $c_0\pt_1$ to each transport term,
which cancel, while the constant $c_0e_1$ is annihilated by $\pt_{11}$, by
$\nabla\cdot$ and by the coupling.  Every norm occurring in
Theorem~\ref{thm:main} is invariant under the boost, so the conclusions
transfer verbatim, with $u$ replaced by $u-c_0e_1$ and the smallness imposed
on $\|(u_0-c_0e_1,\theta_0)\|_{H^2}$.
\end{rmk}

The estimate \eqref{eq:V1} is the dissipation bound supplied directly by the two
dissipative terms of \eqref{eq:NSintro}.  The estimate \eqref{eq:V2} is
different: the flat temperature receives no dissipation at all from
\eqref{eq:NSintro}, the vertical diffusion vanishing on the flat modes, yet it
acquires an integrable-in-time horizontal derivative.

The proof of \cite{ABPW} is an $H^2$ energy method built on anisotropic bounds
for triple products, which rest in turn on the one-dimensional
Gagliardo--Nirenberg inequality.  On the unbounded vertical direction of the
strip that inequality is homogeneous, so in each triple product the factor
estimated in $L^\infty$ contributes half of a dissipated vertical
derivative.  On the circle the homogeneous inequality fails, a nonzero
constant having zero derivative, and its sharp substitute
(Lemma~\ref{lem:sob1d} below) carries an unavoidable additive zero-order
term.  In each triple product on $\T^2$ (Lemma~\ref{lem:triple} below) this
term replaces half of the dissipated vertical derivative by a plain $L^2$
norm.  For the doubly horizontal top-order temperature terms, of which
\[
A_1=-2\int_{\T^2}\pt_1\tilde u_1(\pt_{11}\theta)^2\,dx
\]
is representative, the resulting factor
$\|\pt_{11}\theta\|_{L^2}$ is controlled by neither dissipation integral in
\eqref{eq:V1}, and the time integration of the energy estimate fails.

The difficulty is concentrated on the flat Fourier sector $\Sf$: the
modes $k=(k_1,0)$ with $k_1\ne0$, which carry the flat parts \eqref{eq:vmean}
of the fields.  On the box, unlike on the strip, this
sector holds a positive share of the energy, and the flat temperature
$\Qz\theta$ receives no dissipation at all.  The proof answers this with two
mechanisms.

The first is a null structure (Lemma~\ref{lem:null}).  At a flat mode,
incompressibility reads $ik_1\widehat{u_1}(k_1,0)=0$, so the flat part of the
horizontal velocity vanishes identically: the flat velocity is purely
vertical.  Two consequences follow.  The evolution of the flat sector,
obtained by taking the vertical average of \eqref{eq:NSintro}, involves no
pressure.  And the nonlinear forcing of the flat sector is built exclusively
from the non-flat parts of the fields: products of flat modes alone never
force it (Corollary~\ref{cor:flat}).  In particular the flat--flat part of
the term $A_1$ above, the interaction on which the strip method fails,
vanishes identically on $\T^2$.

The second is a hypocoercive cross term,
\[
\mathscr C=-4\pi^2\kappa\sum_{k_1\ne0}w_{k_1}\beta_{k_1}\,
\Real\big(\widehat a_{k_1}\overline{\widehat b_{k_1}}\big),
\qquad \text{where } a=\Qz u_2,\quad b=\Qz\theta,
\]
that creates the missing flat dissipation.  On $\Sf$ the linearized dynamics
pairs each Fourier mode of the flat velocity with the corresponding mode of
the flat temperature.  The velocity mode is damped by the horizontal
viscosity, the temperature mode is not, and the standard energy dissipates
only the velocity.  Augmenting the energy by $\mathscr C$ changes this.
Through the coupling, the time derivative of $\mathscr C$ produces a negative
multiple of the flat temperature energy, mode by mode, while every error term
carries the damped velocity mode and is absorbed into the viscous
dissipation.  The weight $\beta_{k_1}$ is matched to the decay rate of each
mode pair and $w_{k_1}$ to the $H^2$ energy, both fixed in \eqref{eq:params},
and the resulting damping is $c\,\|\pt_1\Qz\theta\|_{L^2}^2$, one full
horizontal derivative on the undissipated flat temperature.  This is the
source of \eqref{eq:V2}.

The exact $L^2$ identity, the top-order estimate of \S\ref{sec:C4}, and the flat
cross term of \S\ref{sec:flat} are combined in \S\ref{sec:assembly} into a single
differential inequality for an energy equivalent to the $H^2$ norm, the master
inequality \eqref{eq:master} of Theorem~\ref{thm:master}.  Two features make it
close.  First, in the top-order estimate every factor required to be
square-integrable in time is one of the three dissipated quantities appearing in
\eqref{eq:V1}--\eqref{eq:V2}: neither the undissipated second horizontal
derivative of the flat temperature nor the second vertical derivative of the
vorticity ever occupies such a position.  Second, the estimates of
\S\ref{sec:C4} and \S\ref{sec:flat} are pointwise in time and do not assume
\eqref{eq:V2}, which emerges only when \eqref{eq:master} is integrated.  The
$H^2$ norm is tracked through the vorticity, which controls it from above and
below with no intermediate estimate (Lemma~\ref{lem:ell}), and the top norm is
closed differentially, so no semigroup or Duhamel iteration appears.

The proof does not invoke a local well-posedness theory.  The standard
Euler-type local theory is available above the $H^2$ level, where the velocity
gradient is bounded, whereas Theorem~\ref{thm:main}
is stated at exactly $H^2$, at which, in
two dimensions, the gradient just fails to be bounded and the energy method is
borderline.  The partial dissipation provides horizontal smoothing only for
$u$ and vertical smoothing only for $\theta$, and therefore does not supply the
missing full directional control needed to close the standard $H^2$ local
theory.  The solution is instead constructed directly, by a Galerkin scheme to
which the estimates below apply uniformly.

The rest of the paper is organized as follows.  Section~\ref{sec:prelim} fixes
notation and proves the anisotropic inequalities, the null structure and the
elliptic equivalence.  Section~\ref{sec:C4} proves the top-order estimate,
Section~\ref{sec:flat} the flat remainder bounds, and Section~\ref{sec:assembly}
assembles the coercive energy, proves the master inequality and derives the
bootstrap.  Section~\ref{sec:construct} constructs the solution, passes the
bounds to the limit, and proves uniqueness, completing the proof of
Theorem~\ref{thm:main}.

\section{Preliminaries: notation, anisotropic inequalities, null structure,
elliptic equivalence}
\label{sec:prelim}

Throughout, $\T^2=[0,2\pi]^2$ and we consider the perturbation system
\eqref{eq:NSintro} under the mean constraints $\int_{\T^2}\theta=\int_{\T^2}u_2=0$
and, in the Galilean frame fixed once and for all by Remark~\ref{rmk:galilean},
$\int_{\T^2}u_1=0$.  The vorticity is $\omega=\pt_1u_2-\pt_2u_1$. It satisfies
the vorticity equation \eqref{eq:vort} below.

\paragraph{Fourier convention.}  $f=\sum_{k\in\mathbb{Z}^2}\hat f(k)e^{ik\cdot x}$ with
Parseval $\|f\|_{L^2(\T^2)}^2=4\pi^2\sum_{k\in\mathbb{Z}^2}|\hat f(k)|^2$.  For functions of $x_1$ alone we use the one-dimensional identities
$\|g\|_{L^2(\T)}^2=2\pi\sum_{k_1}|\hat g(k_1)|^2$ and
$\|g\|_{H^s(\T)}^2=2\pi\sum_{k_1}(1+k_1^2)^s|\hat g(k_1)|^2$.  Sums
over $k$ always run over $\mathbb{Z}^2$ and sums over $k_1$ (resp.\ $k_2$) over
$\mathbb{Z}$. The restriction $\sum_{k_1\ne0}$ means summation over the indicated
index subject to $k_1\ne0$, over $\mathbb{Z}^2$ or over $\mathbb{Z}$ according to
the summand.  Flat quantities such
as $\Qz f$ are measured in $L^2(\T^2)$ (as $x_2$-independent functions), and every
modal sum below carries its Parseval factor explicitly.

\paragraph{Norms.}  Unless a domain is displayed, all norms are taken over $\T^2$:
$\|\cdot\|_{L^2}=\|\cdot\|_{L^2(\T^2)}$ and $\|\cdot\|_{H^s}=\|\cdot\|_{H^s(\T^2)}$, the
latter defined through the Fourier multiplier $\langle k\rangle^s=(1+|k|^2)^{s/2}$, i.e.\
$\|f\|_{H^s(\T^2)}^2=4\pi^2\sum_{k\in\mathbb Z^2}(1+|k|^2)^s|\hat f(k)|^2$.  With this
convention $\|\pt^\alpha f\|_{L^2}\le\|f\|_{H^{|\alpha|}}$ and, in particular,
$\|\Delta f\|_{L^2}\le\|f\|_{H^2}$ hold with constant one, since
$|k^\alpha|^2\le(1+|k|^2)^{|\alpha|}$ and $|k|^4\le(1+|k|^2)^2$. We use such reductions
freely below.  One-dimensional norms over the circle $\T$ carry their domain
explicitly, as in $\|\cdot\|_{L^2(\T)}$ and $\|\cdot\|_{H^2(\T)}$.

Throughout we fix, once and for all, the parameters
\begin{equation}\label{eq:params}
\delta:=\tfrac12\min\{1,\nu\},\quad
\kappa:=\min\Big\{1,\tfrac{1}{4\delta(\frac12+\frac1\nu)}\Big\},\quad
\beta_{k_1}:=\delta\min\{1,(\nu k_1^2)^{-1}\},\quad
w_{k_1}:=1+k_1^4 .
\end{equation}
The choice of $\kappa$ gives the condition \eqref{eq:kappacond} of
Proposition~\ref{prop:manu} below and automatically $\kappa\delta\le\tfrac12$ for
coercivity.  With these choices $\delta,\kappa$ are functions of $\nu$ alone, so
no constant below depends on a free parameter.  We call a constant
\emph{absolute} if it is a pure number, independent of $\nu,\eta,\delta,\kappa$
and of the solution. The dependence of every constant is recorded in the
statement in which it appears.  Most are absolute: in
\S\ref{sec:prelim}--\S\ref{sec:assembly} the viscosities enter only
through Lemma~\ref{lem:mult} and Proposition~\ref{prop:manu}, which involve
$\nu$ alone, and through the final absorption in Theorem~\ref{thm:master}, the
only place where $\eta$ occurs. In \S\ref{sec:construct} the
Gr\"onwall constants of Proposition~\ref{prop:uniq} depend on $\nu,\eta$ as
recorded there.

\subsection{Projections}

Recall from \eqref{eq:hmean}--\eqref{eq:vmean} the horizontal mean $\bar f$
and oscillation $\tilde f$, and the vertical mean $\Qz f$ and remainder
$f^\perp$.  In Fourier variables,
\[
\widehat{\bar f}(k)
=\hat f(k)\mathbf 1_{\{k_1=0\}},
\qquad
\widehat{\Qz f}(k)
=\hat f(k)\mathbf 1_{\{k_2=0\}}.
\]
Partition the nonzero lattice into the vertical, flat, and
generic sectors
\begin{equation}\label{eq:sectors}
\Sv=\{k_1=0,\ k_2\ne0\},\qquad
\Sf=\{k_2=0,\ k_1\ne0\},\qquad
\Sg=\{k_1k_2\ne0\}.
\end{equation}
Thus, $\bar f$ retains the vertical sector $\Sv\cup\{0\}$, while $\Qz f$
retains the flat sector $\Sf\cup\{0\}$.  We call $f^\perp$ the
(vertical) oscillation of $f$, and $\bar f$ the
horizontal mean (the shear part, for the velocity) and $\tilde f$ the
(horizontal) oscillation.  The following lemma collects the
properties of these four projections used throughout the paper.

\begin{lem}[Properties of the averaging projections]\label{lem:proj}
The maps $\bar{(\cdot)}$, $\tilde{(\cdot)}$, $\Qz$, and $(\cdot)^\perp$ are
self-adjoint $L^2(\T^2)$-orthogonal projections, and each is contractive
on $H^s(\T^2)$ for every $s\ge0$. They give the two orthogonal splittings
\[
f=\bar f+\tilde f=\Qz f+f^\perp,
\qquad
\langle\bar f,\tilde f\rangle_{L^2}
=\langle\Qz f,f^\perp\rangle_{L^2}=0.
\]
Consequently,
\begin{equation}\label{eq:pyth}
\|f\|_{L^2}^2
=\|\bar f\|_{L^2}^2+\|\tilde f\|_{L^2}^2
=\|\Qz f\|_{L^2}^2+\|f^\perp\|_{L^2}^2.
\end{equation}
Each projection commutes with the spatial derivatives $\pt_1$ and $\pt_2$. For time-dependent functions of sufficient regularity, it also commutes
with $\pt_t$. Consequently, for every spatial multi-index $\alpha$ for which
the derivatives below exist,
\begin{equation}\label{eq:pyth-d}
\|\pt^\alpha f\|_{L^2}^2
=\|\pt^\alpha\bar f\|_{L^2}^2
 +\|\pt^\alpha\tilde f\|_{L^2}^2
=\|\pt^\alpha\Qz f\|_{L^2}^2
 +\|\pt^\alpha f^\perp\|_{L^2}^2.
\end{equation}
Moreover,
\begin{equation}\label{eq:kill}
\overline{\pt_1g}=0,\qquad
\Qz\pt_2g=0,\qquad
\pt_1\bar g=0,\qquad
\pt_2\Qz g=0.
\end{equation}
Finally, the following Poincar\'e--Wirtinger inequalities hold: for every $s\ge0$
and every $g\in H^{s+1}(\T^2)$,
\begin{equation}\label{eq:poincare}
\|\tilde g\|_{H^s}
\le \|\pt_1\tilde g\|_{H^s},
\qquad
\|g^\perp\|_{H^s}
\le \|\pt_2g^\perp\|_{H^s}.
\end{equation}
\end{lem}

\begin{proof}
Each of the four maps is a Fourier multiplier whose symbol is the indicator
$\mathbf 1_S$ of a set of Fourier modes. For example,
$S=\{k_1=0\}$ for $\bar{(\cdot)}$ and $S=\{k_1\ne0\}$ for
$\tilde{(\cdot)}$. Since
\[
\mathbf 1_S^2=\mathbf 1_S
\qquad\text{and}\qquad
\mathbf 1_S\ \text{is real-valued},
\]
each map satisfies $P^2=P$ and is self-adjoint. Hence each is an
$L^2$-orthogonal projection. Its contractivity on $H^s$ follows from
$|\mathbf 1_S(k)|\le1$, since the multiplier acts diagonally on each Fourier
mode against the weight $\langle k\rangle^{2s}$.
The complementary pairs $(\bar f,\tilde f)$ and $(\Qz f,f^\perp)$ are
supported on disjoint sets of Fourier modes. Their inner products therefore
vanish, and \eqref{eq:pyth} follows from Parseval's identity.
These are fixed Fourier multipliers. Multiplication by their symbols commutes
with the Fourier multipliers associated with $\pt_1$ and $\pt_2$, and their
symbols are independent of time. Hence the projections commute with
$\pt_t,\pt_1,\pt_2$. Applying \eqref{eq:pyth} to $\pt^\alpha f$ and using
this commutation gives \eqref{eq:pyth-d}. The identities
\eqref{eq:kill} also follow directly from periodicity: the average of a pure
derivative in the averaged variable vanishes, while $\bar g$ and $\Qz g$ are
independent of $x_1$ and $x_2$, respectively.
Finally, $\tilde g$ has zero horizontal mean, so
$\widehat{\tilde g}$ is supported on the set $\{k_1\ne0\}$, where $k_1^2\ge1$.
Therefore, by Parseval's identity, for every $s\ge0$,
\[
\|\tilde g\|_{H^s}^2
=4\pi^2\sum_{k_1\ne0}
 (1+|k|^2)^s\,|\widehat{\tilde g}(k)|^2
\le
4\pi^2\sum_{k_1\ne0}
 (1+|k|^2)^s\,k_1^2\,|\widehat{\tilde g}(k)|^2
=\|\pt_1\tilde g\|_{H^s}^2.
\]
The proof of the second inequality in \eqref{eq:poincare} is identical,
using that $\widehat{g^\perp}$ is supported on the set $\{k_2\ne0\}$.
\end{proof}

In Lemma~\ref{lem:proj} the projections $\bar f$ and $\Qz f$ are regarded as
functions on $\T^2$, and the projection bound has sharp constant $1$.  Flat
quantities such as $\Qz F$, being functions of $x_1$ alone, are also measured in the
one-dimensional norms $H^s(\T)$. The next lemma records the corresponding
dimension-reduction estimate, whose sharp constant is $1/\sqrt{2\pi}$.

\begin{lem}[Sharp bound for vertical averaging]\label{lem:avg}
For every $s\ge0$ and every $F\in H^s(\T^2)$,
\[
\|\Qz F\|_{H^s(\T)}\ \le\ \frac{1}{\sqrt{2\pi}}\,\|F\|_{H^s(\T^2)} .
\]
In particular
$\|\Qz F\|_{L^2(\T)}\le\tfrac{1}{\sqrt{2\pi}}\|F\|_{L^2(\T^2)}$ and
$\|\Qz F\|_{H^2(\T)}\le\tfrac{1}{\sqrt{2\pi}}\|F\|_{H^2(\T^2)}$.
The constant $1/\sqrt{2\pi}$ is sharp.  The same bound holds, by symmetry, for
the horizontal average: $\|\bar F\|_{H^s(\T)}\le(2\pi)^{-1/2}\|F\|_{H^s(\T^2)}$.
\end{lem}

\begin{proof}
Vertical averaging selects precisely the modes with $k_2=0$:
\[
\Qz F(x_1)=\sum_{k_1\in\mathbb Z}\widehat F(k_1,0)\,e^{ik_1x_1}.
\]
Hence, by Parseval and the Fourier-multiplier definition of the Sobolev norms,
\[
\|\Qz F\|_{H^s(\T)}^2
=2\pi\sum_{k_1\in\mathbb Z}(1+k_1^2)^s\,\big|\widehat F(k_1,0)\big|^2
\le2\pi\sum_{(k_1,k_2)\in\mathbb Z^2}(1+k_1^2+k_2^2)^s\,\big|\widehat F(k_1,k_2)\big|^2
=\frac{1}{2\pi}\,\|F\|_{H^s(\T^2)}^2 ,
\]
and taking square roots gives the inequality.  For sharpness, take any nonzero
$F(x_1,x_2)=\phi(x_1)$ independent of $x_2$: then $\Qz F=\phi$ and
$\|F\|_{H^s(\T^2)}^2=2\pi\|\phi\|_{H^s(\T)}^2$, so equality holds and $1/\sqrt{2\pi}$
cannot be improved.
\end{proof}

\begin{lem}[Explicit $L^\infty$ bound]\label{lem:linf}
For every $f\in H^2(\T^2)$,
\begin{equation}\label{eq:linf}
\|f\|_{L^\infty(\T^2)}\ \le\ (2\pi)^{-1}\sqrt S\,\|f\|_{H^2(\T^2)},
\qquad
S:=\sum_{k\in\mathbb Z^2}\frac{1}{(1+|k|^2)^2}\ (\le4).
\end{equation}
The constant is absolute.
\end{lem}

\begin{proof}
By Cauchy--Schwarz on the Fourier series,
\[
\|f\|_{L^\infty}\le\sum_k|\widehat f(k)|
\le\Big(\sum_k(1+|k|^2)^{-2}\Big)^{1/2}\Big(\sum_k(1+|k|^2)^{2}|\widehat f(k)|^2\Big)^{1/2}
=(2\pi)^{-1}\sqrt S\,\|f\|_{H^2}.
\]  The series defining $S$ converges, by
comparison with $\int_{\R^2}(1+|x|^2)^{-2}dx=\pi$, and direct summation gives
$S=3.2266\ldots\le4$.
\end{proof}

\subsection{Sobolev and anisotropic product estimates}

\begin{lem}[1-D Sobolev on $\T$]
\label{lem:sob1d}
For $g\in H^1(\T)$,
\[
\|g\|_{L^\infty(\T)}\le\sqrt2\,\|g\|_{L^2(\T)}^{1/2}\|g'\|_{L^2(\T)}^{1/2}
+(2\pi)^{-1/2}\|g\|_{L^2(\T)} .
\]
If moreover $\int_\T g=0$, the additive term drops:
$\|g\|_{L^\infty(\T)}\le\sqrt2\,\|g\|_{L^2(\T)}^{1/2}\|g'\|_{L^2(\T)}^{1/2}$.
\end{lem}

\begin{proof}
Assume first $\int_\T g=0$.  Then $g$ vanishes at some point $x_\ast\in\T$, and
for every $x\in\T$, the fundamental theorem of calculus and the Cauchy--Schwarz
inequality give
\[
g(x)^2=g(x_\ast)^2+2\int_{x_\ast}^{x}g\,g'\,dy
\le 2\|g\|_{L^2(\T)}\|g'\|_{L^2(\T)} .
\]
Taking the supremum over $x$ proves the mean-zero statement.  For general $g$,
write $g=\langle g\rangle+(g-\langle g\rangle)$ with
$\langle g\rangle=(2\pi)^{-1}\int_\T g$, so that
$\|g\|_{L^\infty}\le|\langle g\rangle|+\|g-\langle g\rangle\|_{L^\infty}$.  By
Cauchy--Schwarz, $|\langle g\rangle|\le(2\pi)^{-1/2}\|g\|_{L^2}$, while the
mean-zero case applies to $g-\langle g\rangle$, whose derivative is $g'$ and whose
$L^2$ norm is at most $\|g\|_{L^2}$ (orthogonality of the mean).  Combining the
two bounds gives the general statement.
\end{proof}

\begin{lem}[Anisotropic triple product on $\T^2$]
\label{lem:triple}
There is an absolute constant $C$ such that, for $f,g,h$ with the indicated
regularity,
\[
\Big|\int_{\T^2}\!f\,g\,h\,dx\Big|
\le C\,\|f\|_{L^2}^{1/2}\big(\|f\|_{L^2}+\|\pt_1 f\|_{L^2}\big)^{1/2}
\,\|g\|_{L^2}^{1/2}\big(\|g\|_{L^2}+\|\pt_2 g\|_{L^2}\big)^{1/2}\,\|h\|_{L^2}.
\]
If $\tilde f=f$ (zero horizontal mean) the first parenthesis may be replaced by
$\|\pt_1 f\|_{L^2}$, and if $g^\perp=g$ (zero vertical mean) the second may be replaced
by $\|\pt_2 g\|_{L^2}$.
\end{lem}

\begin{proof}
By density it suffices to prove the inequality for smooth $f,g,h$.  For
$x_2\in\T$ write
\[
F(x_2):=\|f(\cdot,x_2)\|_{L^2_{x_1}(\T)},\qquad
G(x_2):=\|g(\cdot,x_2)\|_{L^2_{x_1}(\T)},\qquad
H(x_2):=\|h(\cdot,x_2)\|_{L^2_{x_1}(\T)} .
\]
\emph{Step 1 (H\"older in $x_1$).}  For each fixed $x_2$,
\[
\Big|\int_\T f\,g\,h\,dx_1\Big|
\le\|f(\cdot,x_2)\|_{L^\infty_{x_1}}\,G(x_2)\,H(x_2),
\]
and by Lemma~\ref{lem:sob1d} applied in $x_1$,
\[
\|f(\cdot,x_2)\|_{L^\infty_{x_1}}
\le C\,F(x_2)^{1/2}\big(F(x_2)+\|\pt_1f(\cdot,x_2)\|_{L^2_{x_1}}\big)^{1/2}.
\]

\emph{Step 2 (H\"older in $x_2$).}  Integrating in $x_2$ and applying H\"older's
inequality with exponents $(2,\infty,2)$,
\[
\Big|\int_{\T^2} f\,g\,h\,dx\Big|
\le C\Big(\int_\T F\big(F+\|\pt_1f(\cdot,x_2)\|_{L^2_{x_1}}\big)\,dx_2\Big)^{1/2}
\Big(\sup_{x_2\in\T}G(x_2)\Big)\,\|H\|_{L^2_{x_2}} .
\]
By Fubini's theorem and the Cauchy--Schwarz inequality in $x_2$,
\[
\int_\T F\big(F+\|\pt_1f(\cdot,x_2)\|_{L^2_{x_1}}\big)\,dx_2
\le\|f\|_{L^2(\T^2)}\big(\|f\|_{L^2(\T^2)}+\|\pt_1f\|_{L^2(\T^2)}\big),
\]
and $\|H\|_{L^2_{x_2}}=\|h\|_{L^2(\T^2)}$.

\emph{Step 3 (the supremum of $G$).}  Set
$W(x_2):=G(x_2)^2=\int_\T g(x_1,x_2)^2\,dx_1$.  Then $W\in C^1(\T)$ with
$W'(x_2)=2\int_\T g\,\pt_2g\,dx_1$.  For any $x,y\in\T$,
$W(x)=W(y)+\int_y^xW'\,dz$.  Averaging over $y\in\T$ and using the Cauchy--Schwarz
inequality on $\int_\T|W'|\,dx_2\le2\int_{\T^2}|g||\pt_2g|\,dx$ gives
\[
\sup_{x_2}W\le\frac1{2\pi}\int_\T W\,dx_2+\int_\T|W'|\,dx_2
\le\frac1{2\pi}\|g\|_{L^2(\T^2)}^2+2\|g\|_{L^2(\T^2)}\|\pt_2g\|_{L^2(\T^2)},
\]
hence
\[
\sup_{x_2}G\le C\,\|g\|_{L^2(\T^2)}^{1/2}
\big(\|g\|_{L^2(\T^2)}+\|\pt_2g\|_{L^2(\T^2)}\big)^{1/2}.
\]
Combining Steps 1--3 proves the stated inequality.

\emph{Step 4 (mean-zero refinements).}  If $\tilde f=f$, then
$\|f\|_{L^2}\le\|\pt_1f\|_{L^2}$ by the horizontal Poincar\'e inequality
\eqref{eq:poincare}, so
$\|f\|_{L^2}+\|\pt_1f\|_{L^2}\le2\|\pt_1f\|_{L^2}$ and the first parenthesis may be
replaced by $\|\pt_1f\|_{L^2}$ after enlarging $C$.  If $g^\perp=g$, then
$\|g\|_{L^2}\le\|\pt_2g\|_{L^2}$ by the vertical Poincar\'e inequality, and the
second parenthesis may likewise be replaced by $\|\pt_2g\|_{L^2}$.  The inequality
is the $\T^2$ analogue of Lemmas~2.3--2.4 of \cite{ABPW}, the additive lower-order
term in the $g$-factor being the only difference from the strip.
\end{proof}

\subsection{The null structure of the flat sector}

Recall $\Sf=\{k_2=0,\,k_1\ne0\}$
and that $\Qz$ projects onto $\Sf\cup\{0\}$.

\begin{lem}[Null structure]
\label{lem:null}
Let $u$ be divergence-free and $2\pi$-periodic with $\int_{\T^2}u_1=\int_{\T^2}u_2=0$
(the standing frame). Then:
\begin{enumerate}
\item[\rm(i)] $\widehat{u_1}(k_1,0)=0$ for all $k_1$, equivalently
$\Qz u_1\equiv0$ (so $u_1=u_1^\perp$).
\item[\rm(ii)] $\bar u_2\equiv0$, equivalently $u_2=\tilde u_2$.
\item[\rm(iii)] For any scalar $f$, $\ \Qz(u\cdot\nabla f)=\pt_1\,\Qz(u_1 f)$.
\item[\rm(iv)] $\Qz\,\pt_2 p\equiv0$: the flat sector feels no pressure.
\item[\rm(v)] For any scalar $f$,
\begin{equation}
\Qz(u_1 f)=\Qz\big(u_1^\perp f^\perp\big).
\label{eq:flux}
\end{equation}
\end{enumerate}
\end{lem}

\begin{proof}
(i) Incompressibility reads $ik_1\hat u_1(k)+ik_2\hat u_2(k)=0$. At $k=(k_1,0)$
this is $ik_1\hat u_1(k_1,0)=0$, so $\hat u_1(k_1,0)=0$ for $k_1\ne0$. And
$\hat u_1(0,0)=(4\pi^2)^{-1}\int_{\T^2} u_1=0$ by the frame. Hence
$\Qz u_1=\sum_{k_1\in\mathbb{Z}}\hat u_1(k_1,0)e^{ik_1x_1}=0$.

(ii) At $k=(0,k_2)$ incompressibility gives $ik_2\hat u_2(0,k_2)=0$, so
$\hat u_2(0,k_2)=0$ for $k_2\ne0$, and $\hat u_2(0,0)=(4\pi^2)^{-1}\int_{\T^2} u_2=0$ by
hypothesis. Thus $\bar u_2=\sum_{k_2\in\mathbb{Z}}\hat u_2(0,k_2)e^{ik_2x_2}=0$.

(iii) Since $\nabla\cdot u=0$, $u\cdot\nabla f=\nabla\cdot(uf)=\pt_1(u_1f)+\pt_2(u_2f)$.
By \eqref{eq:kill}, $\Qz\pt_2(u_2f)=0$, while $\Qz\pt_1(u_1f)=\pt_1\Qz(u_1f)$.

(iv) $\Qz\pt_2 p=0$ by \eqref{eq:kill}.

(v) By (i), $u_1=u_1^\perp$. Decompose $f=\Qz f+f^\perp$. Then
\[
\Qz(u_1f)=\Qz\!\big(u_1^\perp\,\Qz f\big)+\Qz\!\big(u_1^\perp f^\perp\big).
\]
The first term vanishes: $\Qz f$ depends only on $x_1$, so it factors out of the
vertical average, $\Qz(u_1^\perp\,\Qz f)=\Qz f\cdot\Qz(u_1^\perp)=0$, since
$\Qz(u_1^\perp)=0$ by definition of the remainder. This leaves \eqref{eq:flux}.
\end{proof}

\begin{cor}[Flat-sector forced system with no flat--flat self-interaction]
\label{cor:flat}
Under \eqref{eq:NSintro}, the flat components $(\Qz u_2,\Qz\theta)$ obey the
forced system
\begin{equation}
\pt_t\Qz u_2=\nu\pt_{11}\Qz u_2+\Qz\theta-\pt_1\Qz(u_1^\perp u_2^\perp),
\qquad
\pt_t\Qz\theta=-\Qz u_2-\pt_1\Qz(u_1^\perp\theta^\perp).
\label{eq:flatsys}
\end{equation}
Its nonlinear forcing $\pt_1\Qz(u_1^\perp f^\perp)$ is built exclusively from the
non-flat parts $u_1^\perp,f^\perp$: the flat sector $\Sf$ is never forced by
products of flat modes alone.
\end{cor}

\begin{proof}
Apply $\Qz$ to the $u_2$- and $\theta$-equations of \eqref{eq:NSintro} and use
Lemma~\ref{lem:null}(iii)--(iv) to remove the pressure and rewrite the advection,
then \eqref{eq:flux} with $f=u_2$ and $f=\theta$. Also
$\Qz\pt_{22}\theta=0$ by \eqref{eq:kill}, and $\Qz\pt_{11}\theta$ does not appear
because $\theta$ has no horizontal thermal diffusion.
\end{proof}

\begin{lem}[Preservation of the mean constraints]\label{lem:means}
Along \eqref{eq:NSintro}, $\frac{d}{dt}\int_{\T^2} u_1=0$, and
$\frac{d}{dt}\int_{\T^2} u_2=\int_{\T^2}\theta$, $\frac{d}{dt}\int_{\T^2}\theta=-\int_{\T^2} u_2$.  Hence the
normalizations $\int_{\T^2} u_1=\int_{\T^2} u_2=\int_{\T^2}\theta=0$, imposed on the data, hold for all
time.
\end{lem}

\begin{proof}
Integrate \eqref{eq:NSintro} over $\T^2$: all transport, pressure, and dissipation
terms integrate to zero by periodicity and incompressibility, leaving the stated
identities.  For the last assertion, $A:=\int_{\T^2}u_2$ and $B:=\int_{\T^2}\theta$
solve the linear system $A'=B$, $B'=-A$ with $A(0)=B(0)=0$, hence vanish
identically, and $\int_{\T^2}u_1$ is constant. 
\end{proof}

\subsection{Elliptic equivalence}

The $H^2$ norms of the velocity and the temperature are captured, up to a factor
two, by their $L^2$ norms together with $\nabla\omega$ and $\Delta\theta$.

\begin{lem}[Elliptic equivalence]\label{lem:ell}
For divergence-free $u$ with $\int_{\T^2} u=0$ and mean-zero $\theta$,
\[
\tfrac12\,\|u\|_{H^2}^2\le\|u\|_{L^2}^2+\|\nabla\omega\|_{L^2}^2\le\|u\|_{H^2}^2,
\qquad
\tfrac12\,\|\theta\|_{H^2}^2\le\|\theta\|_{L^2}^2+\|\Delta\theta\|_{L^2}^2\le\|\theta\|_{H^2}^2,
\]
and, with the same constants,
\[
\tfrac12\,\|\pt_1u\|_{H^2}^2\le\|\pt_1u\|_{L^2}^2+\|\pt_1\nabla\omega\|_{L^2}^2\le\|\pt_1u\|_{H^2}^2,
\quad
\tfrac12\,\|\pt_2\theta\|_{H^2}^2\le\|\pt_2\theta\|_{L^2}^2+\|\pt_2\Delta\theta\|_{L^2}^2\le\|\pt_2\theta\|_{H^2}^2 .
\]
\end{lem}

\begin{proof}
We argue in Fourier variables, with the norm
$\|f\|_{H^2}^2=4\pi^2\sum_{k\in\mathbb{Z}^2}(1+|k|^2)^2|\hat f(k)|^2$.

First, $|\hat\omega(k)|^2=|k|^2|\hat u(k)|^2$ for every $k$: indeed
$\omega=\pt_1u_2-\pt_2u_1$ gives
$\hat\omega(k)=i\big(k_1\hat u_2(k)-k_2\hat u_1(k)\big)$, while
$\nabla\cdot u=0$ gives $k_1\hat u_1(k)+k_2\hat u_2(k)=0$, so that, by the Lagrange
identity,
\[
|\hat\omega(k)|^2
=\big|k_1\hat u_2-k_2\hat u_1\big|^2+\underbrace{\big|k_1\hat u_1+k_2\hat u_2\big|^2}_{=0}
=(k_1^2+k_2^2)\big(|\hat u_1|^2+|\hat u_2|^2\big)=|k|^2|\hat u(k)|^2 .
\]
Since $\widehat{\pt_j\omega}(k)=ik_j\hat\omega(k)$, Parseval gives
\[
\|u\|_{L^2}^2=4\pi^2\sum_{k}|\hat u(k)|^2,
\qquad
\|\nabla\omega\|_{L^2}^2=4\pi^2\sum_{k}\sum_{j=1}^{2}k_j^2|\hat\omega(k)|^2
=4\pi^2\sum_{k}|k|^2|\hat\omega(k)|^2 ,
\]
and $|k|^2|\hat\omega(k)|^2=|k|^4|\hat u(k)|^2$ by the above, so mode by mode
\[
|\hat u(k)|^2+|k|^2|\hat\omega(k)|^2=(1+|k|^4)\,|\hat u(k)|^2 ,
\qquad\text{i.e.}\qquad
\|u\|_{L^2}^2+\|\nabla\omega\|_{L^2}^2=4\pi^2\sum_{k}(1+|k|^4)|\hat u(k)|^2 .
\]
Next, for $\tau\ge0$,
\[
\tfrac12(1+\tau)^2\ \le\ 1+\tau^2\ \le\ (1+\tau)^2 ,
\]
the left inequality being $(t-1)^2\ge0$ after expansion and the right one $2t\ge0$. With $\tau=|k|^2$ this reads $\tfrac12(1+|k|^2)^2\le1+|k|^4\le(1+|k|^2)^2$.
Multiplying it by $|\hat u(k)|^2$ and summing over $k$ against the factor $4\pi^2$
yields
\[
\tfrac12\|u\|_{H^2}^2\le\|u\|_{L^2}^2+\|\nabla\omega\|_{L^2}^2\le\|u\|_{H^2}^2 .
\]
(The mode $k=0$ is absent because $\int_{\T^2}u=0$.  The same modal inequalities
remain valid at $k=0$, so the zero-mean assumption is not actually needed for this
estimate.)  For $\theta$ the same argument applies verbatim
with $|k|^2|\hat\omega|^2$ replaced by $|k|^4|\hat\theta|^2$, since
$\widehat{\Delta\theta}(k)=-|k|^2\hat\theta(k)$ and hence
$\|\Delta\theta\|_{L^2}^2=4\pi^2\sum_k|k|^4|\hat\theta(k)|^2$.  Finally,
multiplying each modal inequality by $k_1^2$
(resp.\ $k_2^2$) before summation replaces $u$ by $\pt_1u$ and $\omega$ by
$\pt_1\omega$ (resp.\ $\theta$ by $\pt_2\theta$), giving the derivative versions
with the same constants.
\end{proof}

\section{The top-order estimate}
\label{sec:C4}

This section proves the top-order nonlinear estimate.  Every bound is pointwise in time and
holds for arbitrary smooth solutions of \eqref{eq:NSintro}.  Moreover, no smallness and no
time-integrated quantity is used.

\paragraph{Dissipated and bounded quantities.}  Set the \emph{instantaneous}
(pointwise-in-time) quantities
\begin{equation}\label{eq:quantities}
\U:=\|\pt_1u\|_{H^2},\qquad \Tt:=\|\pt_2\theta\|_{H^2},\qquad
\Z:=\|\pt_1\theta\|_{L^2},\qquad M:=\|(u,\theta)\|_{H^2}.
\end{equation}
Since $\Qz$ commutes with $\pt_1$, the splitting
$\pt_1\theta=\pt_1\Qz\theta+\pt_1\theta^\perp$ is the orthogonal decomposition
\eqref{eq:pyth-d}, and the vertical Poincar\'e inequality \eqref{eq:poincare}
applied to $\pt_1\theta^\perp$ (zero vertical mean) gives
\begin{equation}\label{eq:Zsplit}
\Z^2=\|\pt_1\Qz\theta\|_{L^2}^2+\|\pt_1\theta^\perp\|_{L^2}^2
\le\|\pt_1\Qz\theta\|_{L^2}^2+\|\pt_1\pt_2\theta\|_{L^2}^2
\le\|\pt_1\Qz\theta\|_{L^2}^2+\Tt^2 .
\end{equation}

\paragraph{Two norms unavailable in a dissipated position.}  A norm is
unavailable in a dissipated position if it is controlled by none of
$\U,\Tt,\Z$ and hence cannot supply a time-integrable (dissipated) factor.  The two
that arise are $\|\pt_{11}\Qz\theta\|_{L^2}$ (undissipated second horizontal derivative
of the flat temperature) and $\|\pt_{22}\omega\|_{L^2}$ ($\dot H^3$ velocity, no
horizontal derivative).  The former is still bounded by the energy,
$\|\pt_{11}\Qz\theta\|_{L^2}\le M$ by \eqref{eq:pyth-d}, and may occur as an
$M$-controlled coefficient. The latter is not even controlled by $M$.

Throughout, each application of Lemma~\ref{lem:triple} is recorded by
specifying the three factors $(f,g,h)$, where $h$ is the factor estimated in $L^2$ without refinement, $f$ the
factor receiving the additional $\pt_1$-derivative, and $g$ the factor receiving the
additional $\pt_2$-derivative, together with the resulting bound in terms of
$M,\U,\Tt,\Z$.

\subsection{The top-order identity}

By the elliptic equivalence of Lemma~\ref{lem:ell}, the quantities
$\|u\|_{L^2}^2+\|\nabla\omega\|_{L^2}^2$ and
$\|\theta\|_{L^2}^2+\|\Delta\theta\|_{L^2}^2$ control $\|u\|_{H^2}^2$ and
$\|\theta\|_{H^2}^2$ from above and below.  The top-order part of the $H^2$ energy
is therefore carried by $(\nabla\omega,\Delta\theta)$.

\begin{lem}[Top-order energy identity]\label{lem:C4id}
Smooth solutions of \eqref{eq:NSintro} satisfy
\begin{equation}\label{eq:C4id}
\tfrac12\tfrac{d}{dt}\big(\|\nabla\omega\|_{L^2}^2+\|\Delta\theta\|_{L^2}^2\big)
+\nu\|\pt_1\nabla\omega\|_{L^2}^2+\eta\|\pt_2\Delta\theta\|_{L^2}^2
=J_1+J_2,
\end{equation}
where
\[
J_1=-\!\int_{\T^2}\nabla\omega\cdot\nabla u\cdot\nabla\omega\,dx
:=-\sum_{j,k=1}^{2}\int_{\T^2}\pt_ku_j\,\pt_j\omega\,\pt_k\omega\,dx,\quad
J_2=-\!\int_{\T^2}\Delta\theta\,\Delta(u\cdot\nabla\theta)\,dx .
\]
\end{lem}

\begin{proof}
Taking the curl of the velocity equation in \eqref{eq:NSintro} gives the vorticity
equation
\begin{equation}\label{eq:vort}
\pt_t\omega+u\cdot\nabla\omega=\nu\pt_{11}\omega+\pt_1\theta .
\end{equation}

\emph{Velocity part.}  Apply $\pt_k$ ($k=1,2$) to \eqref{eq:vort}, multiply by
$\pt_k\omega$, integrate over $\T^2$, and sum over $k$:
\[
\tfrac12\tfrac{d}{dt}\|\nabla\omega\|_{L^2}^2
+\sum_{k=1}^{2}\int_{\T^2}\pt_k\big(u\cdot\nabla\omega\big)\,\pt_k\omega\,dx
=\nu\sum_{k=1}^{2}\int_{\T^2}\pt_{11}\pt_k\omega\,\pt_k\omega\,dx
+\int_{\T^2}\nabla\pt_1\theta\cdot\nabla\omega\,dx .
\]
Integration by parts in $x_1$ (periodicity) gives
$\int_{\T^2}\pt_{11}\pt_k\omega\,\pt_k\omega\,dx=-\|\pt_1\pt_k\omega\|_{L^2}^2$, and
summing over $k$ yields the dissipation $-\nu\|\pt_1\nabla\omega\|_{L^2}^2$.  For
the nonlinear term, the product rule gives
$\pt_k(u\cdot\nabla\omega)=\pt_ku\cdot\nabla\omega+u\cdot\nabla\pt_k\omega$.  The
second contribution vanishes after summation:
\[
\sum_{k=1}^{2}\int_{\T^2}\big(u\cdot\nabla\pt_k\omega\big)\pt_k\omega\,dx
=\tfrac12\int_{\T^2} u\cdot\nabla|\nabla\omega|^2\,dx
=-\tfrac12\int_{\T^2}(\nabla\cdot u)\,|\nabla\omega|^2\,dx=0
\]
by incompressibility and periodicity.  The first contribution is
$\sum_{j,k=1}^{2}\int_{\T^2}\pt_ku_j\,\pt_j\omega\,\pt_k\omega\,dx=-J_1$.  Hence
\begin{equation}\label{eq:velpart}
\tfrac12\tfrac{d}{dt}\|\nabla\omega\|_{L^2}^2+\nu\|\pt_1\nabla\omega\|_{L^2}^2
=J_1+\int_{\T^2}\nabla\pt_1\theta\cdot\nabla\omega\,dx .
\end{equation}

\emph{Temperature part.}  Apply $\Delta$ to the temperature equation in
\eqref{eq:NSintro}, multiply by $\Delta\theta$, and integrate:
\[
\tfrac12\tfrac{d}{dt}\|\Delta\theta\|_{L^2}^2
+\int_{\T^2}\Delta\big(u\cdot\nabla\theta\big)\,\Delta\theta\,dx
+\int_{\T^2}\Delta u_2\,\Delta\theta\,dx
=\eta\int_{\T^2}\pt_{22}\Delta\theta\,\Delta\theta\,dx
=-\eta\|\pt_2\Delta\theta\|_{L^2}^2,
\]
the last equality by integration by parts in $x_2$.  Hence
\begin{equation}\label{eq:temppart}
\tfrac12\tfrac{d}{dt}\|\Delta\theta\|_{L^2}^2+\eta\|\pt_2\Delta\theta\|_{L^2}^2
=J_2-\int_{\T^2}\Delta u_2\,\Delta\theta\,dx .
\end{equation}

Adding \eqref{eq:velpart} and \eqref{eq:temppart}, the two coupling terms cancel.
Indeed, for divergence-free $u$,
$\pt_1\omega=\pt_{11}u_2-\pt_{12}u_1=\pt_{11}u_2+\pt_{22}u_2=\Delta u_2$, so
$-\int_{\T^2}\Delta u_2\,\Delta\theta=-\int_{\T^2}\pt_1\omega\,\Delta\theta
=\int_{\T^2}\pt_1\nabla\omega\cdot\nabla\theta$, whence
\[
\int_{\T^2}\nabla\pt_1\theta\cdot\nabla\omega-\int_{\T^2}\Delta u_2\,\Delta\theta
=\int_{\T^2}\big(\pt_1\nabla\theta\cdot\nabla\omega+\pt_1\nabla\omega\cdot\nabla\theta\big)
=\int_{\T^2}\pt_1\big(\nabla\theta\cdot\nabla\omega\big)\,dx=0 ,
\]
and \eqref{eq:C4id} follows.  (The transport contribution inside $J_2$, namely
$-\int_{\T^2}\Delta\theta\,u\cdot\nabla\Delta\theta\,dx=0$, is removed at the start of
\S\ref{sec:J2sub}, so that only the commutator terms of $J_2$ are estimated there.)
\end{proof}

\subsection{The velocity block \texorpdfstring{$J_1$}{J1}}

Expanding $J_1=-\int_{\T^2}\pt_ku_j\,\pt_j\omega\,\pt_k\omega$,
\[
J_1=\underbrace{-\!\int_{\T^2}\pt_1u_1(\pt_1\omega)^2}_{J_{11}}
\underbrace{-\!\int_{\T^2}\pt_1u_2\,\pt_1\omega\,\pt_2\omega}_{J_{12}}
\underbrace{-\!\int_{\T^2}\pt_2u_1\,\pt_1\omega\,\pt_2\omega}_{J_{13}}
\underbrace{-\!\int_{\T^2}\pt_2u_2(\pt_2\omega)^2}_{J_{14}} .
\]

\begin{prop}\label{prop:J1}
For any smooth solution, $\ |J_1|\le CM\,\U^2$, with $C$ absolute.
\end{prop}

\begin{proof}
Each term is a product of a first-order velocity factor and two vorticity factors,
estimated by the triple-product Lemma~\ref{lem:triple}, recording each use by the
assignment $(f,g,h)$: it bounds
$\big|\int_{\T^2}fgh\big|$ by the $f$-factor
$\|f\|_{L^2}^{1/2}(\|f\|_{L^2}+\|\pt_1f\|_{L^2})^{1/2}$, the $g$-factor
$\|g\|_{L^2}^{1/2}(\|g\|_{L^2}+\|\pt_2g\|_{L^2})^{1/2}$, and the $h$-factor
$\|h\|_{L^2}$.  We use
throughout that $\omega$ is first order in $u$, so $\|\nabla\omega\|_{L^2}\le M$,
whereas a horizontal derivative on $\omega$ is dissipated,
$\|\pt_1\omega\|_{L^2},\|\pt_1\nabla\omega\|_{L^2}\le\U$, and that horizontal
Poincar\'e \eqref{eq:poincare} converts a horizontally mean-zero factor into a
$\pt_1$-derivative, e.g.\
$\|\pt_2\tilde\omega\|_{L^2}\le\|\pt_1\pt_2\omega\|_{L^2}\le\U$.  The aim for each
term is the form $M\cdot\U\cdot\U=CM\U^2$.

\medskip\noindent\emph{Estimate of $J_{11}=-\int_{\T^2}\pt_1u_1(\pt_1\omega)^2$.}  Use the two
copies of $\pt_1\omega$ as the $f$- and $h$-factors and $\pt_1u_1$ as the
$g$-factor.  The $f$-factor uses $\pt_1(\pt_1\omega)=\pt_{11}\omega$, so it is
$\lesssim\U$, the $h$-factor is $\|\pt_1\omega\|_{L^2}\le\U$, and the $g$-factor,
built from $\pt_1u_1$ and $\pt_2(\pt_1u_1)$ (both second order, hence $\le M$), is
$\lesssim M$.  Thus $|J_{11}|\le C\,\U\cdot M\cdot\U=CM\U^2$.

\medskip\noindent\emph{Estimate of $J_{12}=-\int_{\T^2}\pt_1u_2\,\pt_1\omega\,\pt_2\omega$.}  Use
$\pt_1u_2$ as the $f$-factor (via $\pt_{11}u_2$, so $\lesssim\U$), $\pt_1\omega$ as the
$g$-factor (via $\pt_1\pt_2\omega$, so $\lesssim\U$), and $\pt_2\omega$ as the
$h$-factor ($\le\|\nabla\omega\|_{L^2}\le M$).  Thus $|J_{12}|\le CM\U^2$.

\medskip\noindent\emph{Estimate of $J_{13}=-\int_{\T^2}\pt_2u_1\,\pt_1\omega\,\pt_2\omega$.}  The
velocity factor $\pt_2u_1$ contains the undamped shear $\pt_2\bar u_1$, so we split
$u_1=\bar u_1+\tilde u_1$ and $\omega=\bar\omega+\tilde\omega$. Since
$\pt_1\omega=\pt_1\tilde\omega$, four products arise.
\begin{itemize}
\item[\rm(i)] \emph{Shear against the mean vorticity,}
$\int_{\T^2}\pt_2\bar u_1\,\pt_1\tilde\omega\,\pt_2\bar\omega$: both $\pt_2\bar u_1$
and $\pt_2\bar\omega$ depend on $x_2$ alone and $\int_\T\pt_1\tilde\omega\,dx_1=0$, so
the term vanishes.
\item[\rm(ii)] \emph{Shear against the oscillatory vorticity,}
$\int_{\T^2}\pt_2\bar u_1\,\pt_1\tilde\omega\,\pt_2\tilde\omega$: the shear is a
function of $x_2$ only, so bound it in $L^\infty_{x_2}$,
$\|\pt_2\bar u_1\|_{L^\infty_{x_2}}\le C\|\bar u_1\|_{H^2(\T)}\le CM$, and the other
two factors in $L^2$, $\|\pt_1\omega\|_{L^2}\le\U$ and
$\|\pt_2\tilde\omega\|_{L^2}\le\U$ (horizontal Poincar\'e), so that the product is $\le CM\U^2$.
\item[\rm(iii)] \emph{Oscillatory velocity against the mean vorticity,}
$\int_{\T^2}\pt_2\tilde u_1\,\pt_1\tilde\omega\,\pt_2\bar\omega$: use $\pt_2\tilde u_1$
as the $f$-factor (mean-zero, so it reduces to $\|\pt_1\pt_2\tilde u_1\|_{L^2}\le\U$),
$\pt_1\tilde\omega$ as the $g$-factor (via $\pt_1\pt_2\omega$, so $\lesssim\U$), and the
mean $\pt_2\bar\omega$ as the $h$-factor ($\le\|\nabla\omega\|_{L^2}\le M$), so that the product is $\le CM\U^2$.
\item[\rm(iv)] \emph{Oscillatory against oscillatory,}
$\int_{\T^2}\pt_2\tilde u_1\,\pt_1\tilde\omega\,\pt_2\tilde\omega$: use $\pt_2\tilde\omega$
as the $f$-factor ($\|\pt_1\pt_2\tilde\omega\|_{L^2}\le\U$), $\pt_2\tilde u_1$ as the
$g$-factor (via the second-order $\pt_{22}\tilde u_1$, so $\lesssim M$), and
$\pt_1\tilde\omega$ as the $h$-factor ($\le\U$), so that the product is $\le CM\U^2$.
\end{itemize}
Hence $|J_{13}|\le CM\U^2$.

\medskip\noindent\emph{Estimate of $J_{14}=-\int_{\T^2}\pt_2u_2(\pt_2\omega)^2$.}
Incompressibility together with \eqref{eq:kill} gives
$\pt_2u_2=-\pt_1u_1=-\pt_1\tilde u_1$, which rewrites this as
$J_{14}=\int_{\T^2}\pt_1\tilde u_1(\pt_2\omega)^2$, so the velocity factor now carries a
horizontal derivative.  Split $\pt_2\omega=\pt_2\bar\omega+\pt_2\tilde\omega$.
\begin{itemize}
\item[\rm(i)] \emph{Pure mean square,} $\int_{\T^2}\pt_1\tilde u_1(\pt_2\bar\omega)^2=0$,
since $(\pt_2\bar\omega)^2$ depends on $x_2$ alone and $\int_\T\pt_1\tilde u_1\,dx_1=0$.
\item[\rm(ii)] \emph{Cross term,}
$2\int_{\T^2}\pt_1\tilde u_1\,\pt_2\bar\omega\,\pt_2\tilde\omega$.  The $g$-factor
(the $\pt_2$-slot) must be $\pt_1\tilde u_1$: placing either vorticity factor there
would require $\pt_{22}\omega$, a third velocity derivative with no horizontal
derivative, which the dissipation does not control.  Apply Lemma~\ref{lem:triple}
with $(f,g,h)=(\pt_2\tilde\omega,\ \pt_1\tilde u_1,\ \pt_2\bar\omega)$: the $f$-factor
is $\le\U$ since $\pt_2\tilde\omega$ is horizontally mean-zero
($\|\pt_1\pt_2\tilde\omega\|_{L^2}\le\U$), the $g$-factor is $\le\U$
($\|\pt_1\tilde u_1\|_{L^2}+\|\pt_2\pt_1\tilde u_1\|_{L^2}\le C\U$), and
$\|h\|_{L^2}=\|\pt_2\bar\omega\|_{L^2}\le\|\nabla\omega\|_{L^2}\le M$.  Thus
$\le CM\U^2$.
\item[\rm(iii)] \emph{Oscillatory square,}
$\int_{\T^2}\pt_1\tilde u_1(\pt_2\tilde\omega)^2$: now the $h$-factor is the
oscillatory $\pt_2\tilde\omega$, itself $\le\U$ (horizontal Poincar\'e), so it already
supplies one dissipated power and the velocity factor may be taken as the cheaper
$\lesssim M$.  Use $\pt_2\tilde\omega$ as the $f$-factor ($\le\U$), $\pt_1\tilde u_1$
as the $g$-factor (second order, $\lesssim M$), and the other $\pt_2\tilde\omega$ as
the $h$-factor ($\le\U$), so that the product is $\le CM\U^2$.
\end{itemize}
Hence $|J_{14}|\le CM\U^2$.

\medskip Combining the estimates of $J_{11},J_{12},J_{13},J_{14}$ gives $|J_1|\le CM\U^2$.
\end{proof}

\subsection{The temperature block \texorpdfstring{$J_2$}{J2}}\label{sec:J2sub}

Using $\Delta(u\cdot\nabla\theta)=u\cdot\nabla\Delta\theta+\Delta u\cdot\nabla\theta
+2\nabla u:\nabla^2\theta$ and
$\int_{\T^2}\Delta\theta\,u\cdot\nabla\Delta\theta\,dx=\tfrac12\int_{\T^2} u\cdot\nabla|\Delta\theta|^2\,dx=0$
(incompressibility and periodicity),
\[
J_2=\underbrace{-\!\int_{\T^2}\!\Delta\theta\,\Delta u_1\,\pt_1\theta}_{J_{21}}
\underbrace{-\!\int_{\T^2}\!\Delta\theta\,\Delta u_2\,\pt_2\theta}_{J_{22}}
\underbrace{-2\!\int_{\T^2}\!\Delta\theta\,\nabla u_1\!\cdot\!\nabla\pt_1\theta}_{J_{23}}
\underbrace{-2\!\int_{\T^2}\!\Delta\theta\,\nabla u_2\!\cdot\!\nabla\pt_2\theta}_{J_{24}} .
\]

\begin{prop}\label{prop:J2}
For any smooth solution of \eqref{eq:NSintro},
\[
|J_2|\le CM\bigl(\U^2+\Tt^2+\Z^2\bigr),
\]
with $C$ absolute.
\end{prop}

\begin{proof}
Throughout we apply the triple-product estimate of Lemma~\ref{lem:triple}, recording
each use by the assignment $(f,g,h)$, and then use Young's inequality to convert
products of $\U,\Tt,\Z$ into a constant multiple of $\U^2+\Tt^2+\Z^2$.

\medskip\noindent\emph{Estimate of $J_{21}=-\int_{\T^2}\Delta\theta\,\Delta u_1\,\pt_1\theta$.}
Since $\pt_1\theta=\pt_1\tilde\theta$, decompose
\[
\Delta u_1=\pt_{22}\bar u_1+\Delta\tilde u_1,\qquad
\Delta\theta=\pt_{22}\bar\theta+\Delta\tilde\theta,
\]
which splits $J_{21}=J_{211}+J_{212}+J_{213}+J_{214}$ into the four cross terms.

\emph{$J_{211}$.} Both $\pt_{22}\bar\theta$ and $\pt_{22}\bar u_1$ depend on $x_2$ only, so
\[
J_{211}=-\int_{\T}\pt_{22}\bar\theta\,\pt_{22}\bar u_1
\Big(\int_{\T}\pt_1\theta\,dx_1\Big)\,dx_2=0.
\]

\emph{$J_{212}=-\int_{\T^2}\Delta\tilde\theta\,\pt_{22}\bar u_1\,\pt_1\theta$.}
Split $\Delta\tilde\theta=\pt_{11}\tilde\theta+\pt_{22}\tilde\theta$. The
$\pt_{11}\tilde\theta$ contribution vanishes,
\[
-\int_{\T^2}\pt_{11}\tilde\theta\,\pt_{22}\bar u_1\,\pt_1\tilde\theta
=-\tfrac12\int_{\T^2}\pt_{22}\bar u_1\,\pt_1(\pt_1\tilde\theta)^2=0 .
\]
For the $\pt_{22}\tilde\theta$ contribution apply Lemma~\ref{lem:triple} with
$(f,g,h)=(\pt_{22}\tilde\theta,\ \pt_1\theta,\ \pt_{22}\bar u_1)$. Since $\tilde f=f$, the
$f$-factor is $\lesssim\|\pt_1\pt_{22}\tilde\theta\|_{L^2}\le\Tt$, the $g$-factor is
$\|\pt_1\theta\|_{L^2}^{1/2}(\|\pt_1\theta\|_{L^2}+\|\pt_{12}\theta\|_{L^2})^{1/2}
\le\Z^{1/2}(\Z+\Tt)^{1/2}$, and $\|h\|_{L^2}=\|\pt_{22}\bar u_1\|_{L^2}\le M$. Hence
\[
|J_{212}|\le CM\,\Tt(\Z+\Tt)\le CM(\Tt^2+\Z^2).
\]

\emph{$J_{213}=-\int_{\T^2}\pt_{22}\bar\theta\,\Delta\tilde u_1\,\pt_1\theta$.}
Apply Lemma~\ref{lem:triple} with $(f,g,h)=(\Delta\tilde u_1,\ \pt_1\theta,\ \pt_{22}\bar\theta)$.
Since $\tilde f=f$, the refined form of Lemma~\ref{lem:triple} gives the $f$-factor
$\lesssim\|\pt_1\Delta\tilde u_1\|_{L^2}\le\U$, the $g$-factor is again
$\le\Z^{1/2}(\Z+\Tt)^{1/2}$, and $\|h\|_{L^2}=\|\pt_{22}\bar\theta\|_{L^2}\le M$. Thus
\[
|J_{213}|\le CM\bigl(\U^2+\Tt^2+\Z^2\bigr).
\]

\emph{$J_{214}=-\int_{\T^2}\Delta\tilde\theta\,\Delta\tilde u_1\,\pt_1\theta$.}
The same assignment as $J_{213}$ applies, now with $\|h\|_{L^2}=\|\Delta\tilde\theta\|_{L^2}\le M$,
giving $|J_{214}|\le CM(\U^2+\Tt^2+\Z^2)$.

Consequently $|J_{21}|\le CM(\U^2+\Tt^2+\Z^2)$.

\medskip\noindent\emph{Estimate of $J_{22}=-\int_{\T^2}\Delta\theta\,\Delta u_2\,\pt_2\theta$.}
By Lemma~\ref{lem:null}, $\bar u_2=0$, so $\Delta u_2=\Delta\tilde u_2$ has zero horizontal
mean. Apply Lemma~\ref{lem:triple} with $(f,g,h)=(\Delta u_2,\ \pt_2\theta,\ \Delta\theta)$:
since $\tilde f=f$, the $f$-factor is $\lesssim\|\pt_1\Delta u_2\|_{L^2}\le\U$, the $g$-factor
is bounded by
$C\|\pt_2\theta\|_{L^2}^{1/2}\bigl(\|\pt_2\theta\|_{L^2}+\|\pt_{22}\theta\|_{L^2}\bigr)^{1/2}\le C\Tt$,
and $\|h\|_{L^2}=\|\Delta\theta\|_{L^2}\le M$. Therefore
\[
|J_{22}|\le CM\,\U\,\Tt\le CM(\U^2+\Tt^2).
\]

\medskip\noindent\emph{Estimate of $J_{23}=-2\int_{\T^2}\Delta\theta\,\pt_1u_1\,\pt_{11}\theta
-2\int_{\T^2}\Delta\theta\,\pt_2u_1\,\pt_{12}\theta=:A+B$.}
In $A$, expand $\Delta\theta=\pt_{11}\theta+\pt_{22}\theta$ and use $\pt_1u_1=\pt_1\tilde u_1$,
so $A=A_1+A_2$ with
\[
A_1=-2\int_{\T^2}\pt_1\tilde u_1(\pt_{11}\theta)^2,\qquad
A_2=-2\int_{\T^2}\pt_{22}\theta\,\pt_1\tilde u_1\,\pt_{11}\theta .
\]

\emph{$A_2$.} Apply Lemma~\ref{lem:triple} with
$(f,g,h)=(\pt_1\tilde u_1,\ \pt_{22}\theta,\ \pt_{11}\theta)$. Since $\tilde f=f$, the
$f$-factor is $\lesssim\|\pt_{11}\tilde u_1\|_{L^2}\le\U$. Since $g=\pt_{22}\theta$ is a pure
$x_2$-derivative, $\Qz g=0$ by \eqref{eq:kill} and $g^\perp=g$, so the $g$-factor is
$\lesssim\|\pt_{222}\theta\|_{L^2}\le\Tt$. With $\|h\|_{L^2}=\|\pt_{11}\theta\|_{L^2}\le M$,
\[
|A_2|\le CM\,\U\,\Tt\le CM(\U^2+\Tt^2).
\]

\emph{$A_1$ (the term requiring the null structure).} Write $\pt_{11}\theta=\phi+\pt_{11}\theta^\perp$ with
$\phi:=\pt_{11}\Qz\theta$ and expand the square,
\[
A_1=-2\int_{\T^2}\pt_1\tilde u_1\big[\phi^2+2\phi\,\pt_{11}\theta^\perp+(\pt_{11}\theta^\perp)^2\big].
\]
The flat--flat square drops out: since $\phi=\phi(x_1)$,
\[
-2\int_{\T^2}\pt_1\tilde u_1\,\phi^2
=-4\pi\int_{\T}\phi^2\,\pt_1(\Qz\tilde u_1)\,dx_1=0
\]
by $\Qz\tilde u_1=0$ (Lemma~\ref{lem:null}). In the two remaining terms use
$\pt_1\tilde u_1=-\pt_2\tilde u_2$ (incompressibility) and integrate by parts in
$x_2$, noting $\pt_2\phi=0$ by \eqref{eq:kill}:
\[
-2\int_{\T^2}\pt_1\tilde u_1\big[2\phi\,\pt_{11}\theta^\perp+(\pt_{11}\theta^\perp)^2\big]
=2\int_{\T^2}\pt_2\tilde u_2\big[2\phi\,\pt_{11}\theta^\perp+(\pt_{11}\theta^\perp)^2\big]
=-4\int_{\T^2}\tilde u_2\big[\phi\,\pt_{112}\theta^\perp+\pt_{11}\theta^\perp\,\pt_{112}\theta^\perp\big],
\]
the sum of a flat--oscillatory and an oscillatory--oscillatory term.
\begin{itemize}
\item \emph{Oscillatory--oscillatory,} $-4\int_{\T^2}\tilde u_2\,\pt_{11}\theta^\perp\,\pt_{112}\theta^\perp$:
by vertical Poincar\'e $\|\pt_{11}\theta^\perp\|_{L^2}\le\|\pt_{112}\theta^\perp\|_{L^2}\le\Tt$
and $\|\tilde u_2\|_{L^\infty}\le CM$, this is $\le CM\Tt^2$.
\item \emph{Flat--oscillatory,} $-4\int_{\T^2}\tilde u_2\,\phi\,\pt_{112}\theta^\perp$: apply
Lemma~\ref{lem:triple} with $(f,g,h)=(\tilde u_2,\ \phi,\ \pt_{112}\theta^\perp)$. Since
$\tilde f=f$, the $f$-factor is $\lesssim\|\pt_1\tilde u_2\|_{L^2}\le\U$. Since $\pt_2\phi=0$ by
\eqref{eq:kill}, the $g$-factor is $\|\phi\|_{L^2}=\|\pt_{11}\Qz\theta\|_{L^2}\le M$ by
\eqref{eq:pyth-d}. And
$\|h\|_{L^2}=\|\pt_{112}\theta^\perp\|_{L^2}\le\Tt$. Thus this piece is $\le CM\U\Tt$.
Here $\pt_{11}\Qz\theta$ enters only as an $M$-controlled coefficient, never in a
dissipated position.
\end{itemize}
Hence $|A_1|\le CM(\U^2+\Tt^2)$.

In $B$, split $u_1=\bar u_1+\tilde u_1$, so $B=B_{\rm osc}+B_{\rm sh}$.

\emph{$B_{\rm osc}=-2\int_{\T^2}\Delta\theta\,\pt_2\tilde u_1\,\pt_{12}\theta$.}
Apply Lemma~\ref{lem:triple} with $(f,g,h)=(\pt_2\tilde u_1,\ \pt_{12}\theta,\ \Delta\theta)$.
Since $\tilde f=f$, the $f$-factor is $\lesssim\|\pt_1\pt_2\tilde u_1\|_{L^2}\le\U$. Since
$g=\pt_{12}\theta$ has zero vertical mean ($g^\perp=g$), the $g$-factor is
$\lesssim\|\pt_{122}\theta\|_{L^2}\le\Tt$, and $\|h\|_{L^2}=\|\Delta\theta\|_{L^2}\le M$. Thus
$|B_{\rm osc}|\le CM(\U^2+\Tt^2)$.

\emph{$B_{\rm sh}=-2\int_{\T^2}\Delta\theta\,\pt_2\bar u_1\,\pt_{12}\theta$.}
Split $\Delta\theta=\pt_{11}\theta+\pt_{22}\theta$ into $B_{{\rm sh},1}+B_{{\rm sh},2}$. For
$B_{{\rm sh},1}=-2\int_{\T^2}\pt_{11}\theta\,\pt_2\bar u_1\,\pt_{12}\theta$, integrate by
parts in $x_1$ (using $\pt_1\pt_2\bar u_1=0$):
\[
B_{{\rm sh},1}=2\int_{\T^2}\pt_1\theta\,\pt_2\bar u_1\,\pt_{112}\theta .
\]
Because $\bar u_1$ is a function of $x_2$ alone, the one-dimensional Sobolev embedding gives
$\|\pt_2\bar u_1\|_{L^\infty_{x_2}}\le C\|\pt_2\bar u_1\|_{H^1(\T)}\le C\|\bar u_1\|_{H^2(\T)}\le CM$,
requiring no third derivative. Hence
\[
|B_{{\rm sh},1}|\le 2\|\pt_2\bar u_1\|_{L^\infty_{x_2}}\|\pt_1\theta\|_{L^2}\|\pt_{112}\theta\|_{L^2}
\le CM\,\Z\,\Tt\le CM(\Z^2+\Tt^2).
\]
For $B_{{\rm sh},2}=-2\int_{\T^2}\pt_{22}\theta\,\pt_2\bar u_1\,\pt_{12}\theta$ the same shear
bound gives
$|B_{{\rm sh},2}|\le C\|\pt_2\bar u_1\|_{L^\infty_{x_2}}\|\pt_{22}\theta\|_{L^2}\|\pt_{12}\theta\|_{L^2}\le CM\Tt^2$.

Combining, $|J_{23}|\le CM(\U^2+\Tt^2+\Z^2)$.

\medskip\noindent\emph{Estimate of $J_{24}=-2\int_{\T^2}\Delta\theta\,\pt_1u_2\,\pt_{12}\theta
-2\int_{\T^2}\Delta\theta\,\pt_2u_2\,\pt_{22}\theta=:D_1+D_2$.}
In both terms $h=\Delta\theta$ is estimated in $L^2$, $\|h\|_{L^2}\le M$.

\emph{$D_1$.} Apply Lemma~\ref{lem:triple} with
$(f,g,h)=(\pt_1u_2,\ \pt_{12}\theta,\ \Delta\theta)$. Since $f=\pt_1u_2$ has zero horizontal
mean ($\tilde f=f$), the $f$-factor is $\lesssim\|\pt_{11}u_2\|_{L^2}\le\U$. Since
$g=\pt_{12}\theta$ has zero vertical mean ($g^\perp=g$), the $g$-factor is
$\lesssim\|\pt_{122}\theta\|_{L^2}\le\Tt$. Hence $|D_1|\le CM\U\Tt\le CM(\U^2+\Tt^2)$.

\emph{$D_2$.} By incompressibility and \eqref{eq:kill},
$\pt_2u_2=-\pt_1\tilde u_1$.  Apply Lemma~\ref{lem:triple} with $(f,g,h)=(\pt_2u_2,\ \pt_{22}\theta,\ \Delta\theta)$: since $f$ has
zero horizontal mean, the $f$-factor is
$\lesssim\|\pt_1\pt_2u_2\|_{L^2}=\|\pt_{11}\tilde u_1\|_{L^2}\le\U$. Since $g=\pt_{22}\theta$ has zero
vertical mean, the $g$-factor is $\lesssim\|\pt_{222}\theta\|_{L^2}\le\Tt$. Hence
$|D_2|\le CM\U\Tt\le CM(\U^2+\Tt^2)$.

Thus $|J_{24}|\le CM(\U^2+\Tt^2)$.

\medskip Combining the estimates of $J_{21},J_{22},J_{23},J_{24}$ gives
$|J_2|\le CM(\U^2+\Tt^2+\Z^2)$.
\end{proof}

\subsection{Conclusion of the top-order estimate}

\begin{thm}\label{thm:C4}
For any smooth solution of \eqref{eq:NSintro} (no smallness assumed), the top-order
energy obeys, pointwise in time,
\[
\tfrac12\tfrac{d}{dt}\big(\|\nabla\omega\|_{L^2}^2+\|\Delta\theta\|_{L^2}^2\big)
+\nu\|\pt_1\nabla\omega\|_{L^2}^2+\eta\|\pt_2\Delta\theta\|_{L^2}^2
\le C_4M\big(\|\pt_1u\|_{H^2}^2+\|\pt_2\theta\|_{H^2}^2+\|\pt_1\Qz\theta\|_{L^2}^2\big),
\]
where $C_4$ is an absolute constant. In particular the estimate is uniform in
$\nu$ and $\eta$, which appear only as the coefficients on the left.
\end{thm}

\begin{proof}
The left-hand side equals $J_1+J_2$ by \eqref{eq:C4id}.  Propositions~\ref{prop:J1}
and \ref{prop:J2} give $|J_1|+|J_2|\le CM(\U^2+\Tt^2+\Z^2)$ with $C$ absolute,
and \eqref{eq:Zsplit} bounds $\Z^2\le\|\pt_1\Qz\theta\|_{L^2}^2+\Tt^2$. Substituting gives $|J_1|+|J_2|\le CM(\U^2+2\Tt^2+\|\pt_1\Qz\theta\|_{L^2}^2)$,
and $C_4:=2C$ yields the claim.
\end{proof}

\section{The flat cross term and its nonlinear remainders}
\label{sec:flat}

By Corollary~\ref{cor:flat}, the flat variables
$a:=\Qz u_2$, $b:=\Qz\theta$ (functions of $x_1$ alone) satisfy the forced system
\eqref{eq:flatsys} in the form
\begin{equation}\label{eq:flatsysab}
\pt_t a=\nu\pt_{11}a+b+N_a,\qquad \pt_t b=-a+N_b,
\end{equation}
\[
N_a=-\pt_1\Qz\big(u_1^\perp u_2^\perp\big)=:-\pt_1 r,\qquad
N_b=-\pt_1\Qz\big(u_1^\perp\theta^\perp\big)=:-\pt_1 q .
\]
The flat velocity retains its horizontal viscosity, while the flat temperature has
no diffusion.  All bounds below are pointwise in time.

\subsection{The cross term and the remainders}

With the parameters $\delta,\kappa,\beta_{k_1},w_{k_1}$ fixed in
\eqref{eq:params}, introduce the flat cross term
\begin{equation}\label{eq:crossdef}
\mathscr C:=-4\pi^2\kappa\sum_{k_1\ne0}w_{k_1}\beta_{k_1}\,\Real\big(\widehat a_{k_1}\overline{\widehat b_{k_1}}\big).
\end{equation}
Differentiating $\mathscr C$ in time along \eqref{eq:flatsysab} gives
\begin{equation}\label{eq:dCdt}
\frac{d}{dt}\mathscr C
=-4\pi^2\kappa\sum_{k_1\ne0}w_{k_1}\beta_{k_1}\Big(|\widehat b_{k_1}|^2-|\widehat a_{k_1}|^2
-\nu k_1^2\,\Real(\widehat a_{k_1}\overline{\widehat b_{k_1}})\Big)
\;+\;\mathcal R_{c,a}+\mathcal R_{c,b},
\end{equation}
where the first sum, quadratic in the flat unknowns $a,b$, is the linear-dynamics part
(treated in \S\ref{sec:master}), and the two nonlinear contributions from $N_a,N_b$ are
the \emph{remainders}
\begin{equation}\label{eq:remdef}
\mathcal R_{c,a}:=-4\pi^2\kappa\sum_{k_1\ne0}w_{k_1}\beta_{k_1}\,\Real\big(\widehat{N_a}_{k_1}\overline{\widehat b_{k_1}}\big),
\qquad
\mathcal R_{c,b}:=-4\pi^2\kappa\sum_{k_1\ne0}w_{k_1}\beta_{k_1}\,\Real\big(\widehat a_{k_1}\overline{\widehat{N_b}_{k_1}}\big),
\end{equation}
where, by the definitions of $r$ and $q$ above,
\[
\widehat{N_a}_{k_1}=-ik_1\widehat r_{k_1},\qquad
\widehat{N_b}_{k_1}=-ik_1\widehat q_{k_1}.
\]

The remainders are estimated in \S\ref{sec:proof} below, after two preparatory
ingredients: bounds on the Fourier multipliers $w\beta^2$ and $w\beta k_1^2$ and bounds on the fluxes
$q,r$.

\subsection{The two Fourier multipliers}\label{sec:mult}

\begin{lem}[Multiplier bounds]\label{lem:mult}
For every $k_1\in\mathbb Z\setminus\{0\}$,
\begin{align}
w_{k_1}\beta_{k_1}^2&\le\delta^2\Big(1+\tfrac{1}{\nu^2}\Big), \label{eq:m1}\\[1mm]
w_{k_1}\beta_{k_1}k_1^2&\le\delta\Big(1+\tfrac{1}{\nu}\Big)(1+k_1^2)^2. \label{eq:m2}
\end{align}
Thus $w\beta^2$ is a bounded multiplier, while $w\beta k_1^2$ is dominated by the
$H^2(\T)$ Fourier weight.  Both coefficients involve $\nu$ alone, and both are
bounded \emph{uniformly} in $\nu$: since $\delta=\tfrac12\min\{1,\nu\}$,
\begin{equation}\label{eq:muniform}
\delta^2\Big(1+\tfrac{1}{\nu^2}\Big)\le\tfrac12,
\qquad
\delta\Big(1+\tfrac{1}{\nu}\Big)\le1
\qquad\text{for every }\nu>0 .
\end{equation}
\end{lem}

\begin{proof}
From $\beta_{k_1}=\delta\min\{1,(\nu k_1^2)^{-1}\}$ we have
\[
0<\beta_{k_1}\le\delta,\qquad k_1^2\beta_{k_1}\le\tfrac{\delta}{\nu}.
\]
Hence, with $w_{k_1}=1+k_1^4$,
\[
w_{k_1}\beta_{k_1}^2=\beta_{k_1}^2+(k_1^2\beta_{k_1})^2
\le\delta^2+\tfrac{\delta^2}{\nu^2}=\delta^2\Big(1+\tfrac{1}{\nu^2}\Big),
\]
which is \eqref{eq:m1}, and
\[
w_{k_1}\beta_{k_1}k_1^2=\beta_{k_1}k_1^2+(k_1^2\beta_{k_1})\,k_1^4
\le\delta k_1^2+\tfrac{\delta}{\nu}k_1^4
\le\delta\Big(1+\tfrac{1}{\nu}\Big)(1+k_1^2)^2,
\]
which is \eqref{eq:m2} (using $k_1^2\le(1+k_1^2)^2$ and $k_1^4\le(1+k_1^2)^2$).
For \eqref{eq:muniform}, if $\nu\le1$ then $\delta=\nu/2$ and
$\delta^2(1+\nu^{-2})=\tfrac14(\nu^2+1)\le\tfrac12$,
$\delta(1+\nu^{-1})=\tfrac12(\nu+1)\le1$. If $\nu>1$ then $\delta=\tfrac12$ and
$\delta^2(1+\nu^{-2})=\tfrac14(1+\nu^{-2})<\tfrac12$,
$\delta(1+\nu^{-1})=\tfrac12(1+\nu^{-1})<1$.
\end{proof}

\subsection{The two flux estimates}\label{sec:flux}

\begin{lem}[Temperature flux in $L^2$]\label{lem:q}
Under the standing constraints of \S\ref{sec:prelim},
$q=\Qz(u_1^\perp\theta^\perp)$ obeys
\[
\|q\|_{L^2(\T)}\ \le\ (2\pi)^{-3/2}\sqrt S\,M\,\Tt,
\]
with $S$ as in Lemma~\ref{lem:linf}.  The constant is absolute.
\end{lem}

\begin{proof}
By Lemma~\ref{lem:avg} and H\"older's inequality,
\[
\|q\|_{L^2(\T)}
\le\frac{1}{\sqrt{2\pi}}\,\|u_1^\perp\theta^\perp\|_{L^2(\T^2)}
\le\frac{1}{\sqrt{2\pi}}\,\|u_1^\perp\|_{L^\infty(\T^2)}\,\|\theta^\perp\|_{L^2(\T^2)}.
\]
By Lemma~\ref{lem:linf},
$\|u_1^\perp\|_{L^\infty(\T^2)}\le(2\pi)^{-1}\sqrt S\,\|u_1^\perp\|_{H^2(\T^2)}$.
By Lemma~\ref{lem:null}(i), $\Qz u_1=0$, so $u_1^\perp=u_1$ and
$\|u_1^\perp\|_{H^2(\T^2)}\le M$.  Since $\Qz\theta^\perp=0$, the vertical Poincar\'e
inequality \eqref{eq:poincare} gives
\[
\|\theta^\perp\|_{L^2(\T^2)}\le\|\pt_2\theta^\perp\|_{L^2(\T^2)}
=\|\pt_2\theta\|_{L^2(\T^2)}\le\Tt .
\]
Consequently $\|q\|_{L^2(\T)}\le(2\pi)^{-3/2}\sqrt S\,M\Tt$.
\end{proof}

\begin{lem}[Velocity flux in $H^2$]\label{lem:r}
Under the standing constraints of \S\ref{sec:prelim},
$r=\Qz(u_1^\perp u_2^\perp)$ obeys, with $S$ as in Lemma~\ref{lem:linf},
\[
\|r\|_{H^2(\T)}\ \le\ \sqrt{\tfrac{2S}{\pi^3}}\;\|u_1\|_{H^2(\T^2)}\,\|u_2\|_{H^2(\T^2)}
\ \le\ \sqrt{\tfrac{2S}{\pi^3}}\;M\,\U .
\]
The constant is absolute.
\end{lem}

\begin{proof}
\emph{Step 1 (dimension reduction).}  By Lemma~\ref{lem:avg} applied to
$F=u_1^\perp u_2^\perp$,
\[
\|r\|_{H^2(\T)}\ \le\ \frac{1}{\sqrt{2\pi}}\,\|u_1^\perp u_2^\perp\|_{H^2(\T^2)} .
\]

\emph{Step 2 (algebra property of $H^2(\T^2)$ with explicit constant).}  We claim
that, for $f,g\in H^2(\T^2)$,
\[
\|fg\|_{H^2(\T^2)}\ \le\ \frac{2\sqrt S}{\pi}\,\|f\|_{H^2(\T^2)}\,\|g\|_{H^2(\T^2)} .
\]
Indeed, the Fourier coefficients of the product are the convolution
$\widehat{fg}(k)=\sum_{j}\widehat f(j)\,\widehat g(k-j)$, and by the triangle
inequality $|k|^2\le2|j|^2+2|k-j|^2$,
\[
1+|k|^2\ \le\ 2\big[(1+|j|^2)+(1+|k-j|^2)\big] ,
\]
so, with $\mu(j):=1+|j|^2$,
\[
(1+|k|^2)\,|\widehat{fg}(k)|
\ \le\ 2\big[(\mu|\widehat f|)*|\widehat g|\big](k)
+2\big[|\widehat f|*(\mu|\widehat g|)\big](k) .
\]
By Young's convolution inequality ($\ell^2*\ell^1\subset\ell^2$),
\[
\big\|(\mu|\widehat f|)*|\widehat g|\big\|_{\ell^2}
\le\|\mu\widehat f\|_{\ell^2}\,\|\widehat g\|_{\ell^1},
\]
where $\|\mu\widehat f\|_{\ell^2}=(2\pi)^{-1}\|f\|_{H^2(\T^2)}$ by Parseval, and
$\|\widehat g\|_{\ell^1}\le(2\pi)^{-1}\sqrt S\,\|g\|_{H^2(\T^2)}$ by the
Cauchy--Schwarz step in the proof of Lemma~\ref{lem:linf}. The symmetric term
is bounded in the same way.  Multiplying by the Parseval factor $2\pi$ of the $H^2(\T^2)$ norm,
\[
\|fg\|_{H^2(\T^2)}
\ \le\ 2\pi\cdot2\cdot\Big[\frac{\|f\|_{H^2}}{2\pi}\cdot\frac{\sqrt S\,\|g\|_{H^2}}{2\pi}
+\frac{\sqrt S\,\|f\|_{H^2}}{2\pi}\cdot\frac{\|g\|_{H^2}}{2\pi}\Big]
=\frac{2\sqrt S}{\pi}\,\|f\|_{H^2}\|g\|_{H^2},
\]
which proves the claim.  Combining Steps 1--2 and
$\tfrac{1}{\sqrt{2\pi}}\cdot\tfrac{2\sqrt S}{\pi}=\sqrt{2S/\pi^3}$,
\[
\|r\|_{H^2(\T)}\ \le\ \sqrt{\tfrac{2S}{\pi^3}}\;
\|u_1^\perp\|_{H^2(\T^2)}\,\|u_2^\perp\|_{H^2(\T^2)} .
\]

\emph{Step 3 (removing the projections).}  By Lemma~\ref{lem:proj}, $I-\Qz$ is an
orthogonal projection commuting with derivatives, hence contractive on $H^2$, so
\[
\|u_1^\perp\|_{H^2(\T^2)}\le\|u_1\|_{H^2(\T^2)}\le M,
\qquad
\|u_2^\perp\|_{H^2(\T^2)}\le\|u_2\|_{H^2(\T^2)} .
\]

\emph{Step 4 (Poincar\'e for $u_2$).}  By Lemma~\ref{lem:null}(ii), $\bar u_2=0$,
so $\widehat{u_2}$ is supported on $\{k_1\ne0\}$, where $k_1^2\ge1$.  Hence
\[
\|u_2\|_{H^2(\T^2)}^2
=4\pi^2\sum_{k_1\ne0}(1+|k|^2)^2|\widehat{u_2}(k)|^2
\le4\pi^2\sum_{k_1\ne0}(1+|k|^2)^2k_1^2\,|\widehat{u_2}(k)|^2
=\|\pt_1u_2\|_{H^2(\T^2)}^2\le\U^2 .
\]

Combining Steps 1--4 gives $\|r\|_{H^2(\T)}\le\sqrt{2S/\pi^3}\,M\U$.
\end{proof}

\subsection{The remainder estimates}\label{sec:proof}

\begin{thm}\label{thm:rem}
For any smooth solution (no smallness assumed), pointwise in time,
\[
|\mathcal R_{c,a}|\le C_{\mathrm{rem}}\,M\,\|\pt_1\Qz\theta\|_{L^2}\,\|\pt_1u\|_{H^2},
\qquad
|\mathcal R_{c,b}|\le C_{\mathrm{rem}}\,M\,\|\pt_1u\|_{H^2}\,\|\pt_2\theta\|_{H^2},
\]
where $C_{\mathrm{rem}}$ is an absolute constant, uniform over
$\kappa\in(0,1]$ and $\delta\le\tfrac12\min\{1,\nu\}$, and in particular
independent of $\nu,\eta$. One may take
\[
C_{\mathrm{rem}}=\frac{2\sqrt S}{\pi}\ \le\ \frac65,
\]
with $S=\sum_{k\in\mathbb Z^2}(1+|k|^2)^{-2}=3.2266\ldots$ as in Lemma~\ref{lem:linf}.
\end{thm}

\begin{proof}
\mbox{}

\paragraph{Bound for $\mathcal R_{c,b}$ (temperature flux, $L^2$ suffices).}
By \eqref{eq:remdef} and $\widehat{N_b}_{k_1}=-ik_1\widehat q_{k_1}$, with $\kappa\le1$,
\[
|\mathcal R_{c,b}|\ \le\ 4\pi^2\sum_{k_1\ne0}w_{k_1}\beta_{k_1}|k_1|\,|\widehat a_{k_1}|\,|\widehat q_{k_1}|
=4\pi^2\sum_{k_1\ne0}\Big(w_{k_1}^{1/2}\nu^{1/2}|k_1|\,|\widehat a_{k_1}|\Big)
\Big(\tfrac{w_{k_1}^{1/2}\beta_{k_1}}{\nu^{1/2}}\,|\widehat q_{k_1}|\Big),
\]
so Cauchy--Schwarz gives
\[
|\mathcal R_{c,b}|\ \le\ 4\pi^2
\Big(\sum_{k_1\ne0}w_{k_1}\,\nu k_1^2\,|\widehat a_{k_1}|^2\Big)^{1/2}
\Big(\sum_{k_1\ne0}\frac{w_{k_1}\beta_{k_1}^2}{\nu}\,|\widehat q_{k_1}|^2\Big)^{1/2}.
\]
First factor: $w_{k_1}=1+k_1^4\le(1+k_1^2)^2$, so, by the one-dimensional
Parseval identity, the commutation $\pt_1\Qz u_2=\Qz(\pt_1u_2)$, and Lemma~\ref{lem:avg},
\[
\sum_{k_1\ne0} w_{k_1}\nu k_1^2|\widehat a_{k_1}|^2
\le \nu\sum_{k_1\ne0}(1+k_1^2)^2k_1^2|\widehat a_{k_1}|^2
= \frac{\nu}{2\pi}\,\|\pt_1\Qz u_2\|_{H^2(\T)}^2
\le \frac{\nu}{(2\pi)^2}\,\|\pt_1u_2\|_{H^2(\T^2)}^2
\le \frac{\nu}{(2\pi)^2}\,\U^2 ,
\]
so the first factor is $\le\nu^{1/2}(2\pi)^{-1}\,\U$.
Second factor: by \eqref{eq:m1},
$w\beta^2/\nu\le\delta^2(1+\nu^{-2})/\nu$, and
$\sum_{k_1\ne0}|\widehat q_{k_1}|^2\le(2\pi)^{-1}\|q\|_{L^2(\T)}^2$, so the second
factor is
$\le\delta\sqrt{1+\nu^{-2}}\;\nu^{-1/2}(2\pi)^{-1/2}\,\|q\|_{L^2(\T)}$, involving only
the $L^2$ norm of $q$.  Multiplying the two factors, the powers $\nu^{\pm1/2}$ cancel,
and since $\delta\le\tfrac12\min\{1,\nu\}$,
\[
\delta\sqrt{1+\nu^{-2}}
=\tfrac12\sqrt{\min\{1,\nu\}^2(1+\nu^{-2})}\ \le\ \tfrac{\sqrt2}{2}
\qquad\text{for every }\nu>0 .
\]
With Lemma~\ref{lem:q}, $\|q\|_{L^2(\T)}\le(2\pi)^{-3/2}\sqrt S\,M\Tt$, and the
collected coefficient is $4\pi^2(\sqrt2/2)(2\pi)^{-3}\sqrt S=\sqrt{2S}/(4\pi)$.
Altogether
\[
|\mathcal R_{c,b}|\ \le\ \frac{\sqrt{2S}}{4\pi}\,M\,\U\,\Tt
\ \le\ C_{\mathrm{rem}}\,M\,\|\pt_1u\|_{H^2}\|\pt_2\theta\|_{H^2}.
\]

\paragraph{Bound for $\mathcal R_{c,a}$ (velocity flux, exactly $H^2$).}
By \eqref{eq:remdef} and $\widehat{N_a}_{k_1}=-ik_1\widehat r_{k_1}$,
\[
|\mathcal R_{c,a}|\ \le\ 4\pi^2\sum_{k_1\ne0}w_{k_1}\beta_{k_1}|k_1|\,|\widehat r_{k_1}|\,|\widehat b_{k_1}|
=4\pi^2\sum_{k_1\ne0}\Big(w_{k_1}^{1/2}\beta_{k_1}^{1/2}|\widehat b_{k_1}|\Big)
\Big(w_{k_1}^{1/2}\beta_{k_1}^{1/2}|k_1|\,|\widehat r_{k_1}|\Big),
\]
so Cauchy--Schwarz gives
\[
|\mathcal R_{c,a}|\ \le\ 4\pi^2
\Big(\sum_{k_1\ne0}w_{k_1}\beta_{k_1}|\widehat b_{k_1}|^2\Big)^{1/2}
\Big(\sum_{k_1\ne0}w_{k_1}\beta_{k_1}k_1^2\,|\widehat r_{k_1}|^2\Big)^{1/2}.
\]
First factor: from $\beta_{k_1}\le\delta$ and $k_1^2\beta_{k_1}\le\delta/\nu$ (as in
Lemma~\ref{lem:mult}), $w_{k_1}\beta_{k_1}=\beta_{k_1}+k_1^2(k_1^2\beta_{k_1})
\le\delta+\tfrac{\delta}{\nu}k_1^2\le\delta(1+\nu^{-1})\,k_1^2$ (since $k_1^2\ge1$), whence
\[
\sum_{k_1\ne0} w_{k_1}\beta_{k_1}|\widehat b_{k_1}|^2
\le \delta(1+\nu^{-1})\sum_{k_1\ne0} k_1^2|\widehat b_{k_1}|^2
=\delta(1+\nu^{-1})\,(2\pi)^{-2}\,\|\pt_1\Qz\theta\|_{L^2}^2 ,
\]
by Parseval on $\T^2$ ($\widehat b_{k_1}=\widehat\theta(k_1,0)$).
Second factor: by \eqref{eq:m2},
$w\beta k_1^2\le\delta(1+\nu^{-1})(1+k_1^2)^2$, hence
\[
\sum_{k_1\ne0} w_{k_1}\beta_{k_1}k_1^2|\widehat r_{k_1}|^2
\le \delta(1+\nu^{-1})\sum_{k_1\ne0}(1+k_1^2)^2|\widehat r_{k_1}|^2
\le \delta(1+\nu^{-1})\,(2\pi)^{-1}\,\|r\|_{H^2(\T)}^2
\]
(the sum omits the zero mode $|\widehat r_0|^2$, which the norm contains), so the
bound involves the $H^2$ norm of $r$ and no higher derivative.  Multiplying the two
factors, the coefficient is
\[
\delta(1+\nu^{-1})\,(2\pi)^{-3/2},
\qquad
\delta(1+\nu^{-1})\le\tfrac12\min\{1,\nu\}\,\frac{\nu+1}{\nu}\ \le\ 1
\quad\text{for every }\nu>0 .
\]
With Lemma~\ref{lem:r}, $\|r\|_{H^2(\T)}\le\sqrt{2S/\pi^3}\,M\U$, and the collected
coefficient is $4\pi^2(2\pi)^{-3/2}\sqrt{2S/\pi^3}=2\sqrt S/\pi=C_{\mathrm{rem}}$.
Altogether
\[
|\mathcal R_{c,a}|\ \le\ C_{\mathrm{rem}}\,M\,\|\pt_1\Qz\theta\|_{L^2}\,\|\pt_1u\|_{H^2}. \qedhere
\]
\end{proof}

\section{The coercive energy, the master inequality and the bootstrap}
\label{sec:assembly}

This section combines the estimates of \S\ref{sec:C4}--\S\ref{sec:flat} into a
single differential inequality for a coercive energy, and derives from it the
continuity bootstrap used in \S\ref{sec:construct}.

\subsection{The \texorpdfstring{$L^2$}{L2} identity}

\begin{lem}[Exact $L^2$ identity]\label{lem:L2}
Smooth solutions of \eqref{eq:NSintro} obey
\[
\tfrac12\tfrac{d}{dt}\|(u,\theta)\|_{L^2}^2+\nu\|\pt_1u\|_{L^2}^2+\eta\|\pt_2\theta\|_{L^2}^2=0 .
\]
\end{lem}

\begin{proof}
Test the $u$-equation with $u$ and the $\theta$-equation with $\theta$.  Transport:
$\int_{\T^2}(u\cdot\nabla u)\cdot u=\tfrac12\int_{\T^2} u\cdot\nabla|u|^2=0$ and likewise for
$\theta$, by $\nabla\cdot u=0$ and periodicity.  Pressure:
$\int_{\T^2}\nabla p\cdot u=-\int_{\T^2} p\,\nabla\cdot u=0$.  Dissipation:
$\int_{\T^2}\nu\pt_{11}u\cdot u=-\nu\|\pt_1u\|_{L^2}^2$,
$\int_{\T^2}\eta\pt_{22}\theta\,\theta=-\eta\|\pt_2\theta\|_{L^2}^2$.  Buoyancy/coupling:
$\int_{\T^2}\theta e_2\cdot u+\int_{\T^2}(-u_2)\theta=\int_{\T^2}\theta u_2-\int_{\T^2} u_2\theta=0$.
\end{proof}

\subsection{The combined energy and its two structural properties}\label{sec:energy}

Recall the flat cross term $\mathscr C$ defined in \eqref{eq:crossdef}, and
define
\begin{equation}\label{eq:energy}
\mathscr E_0:=\tfrac12\|(u,\theta)\|_{L^2}^2+\tfrac12\big(\|\nabla\omega\|_{L^2}^2+\|\Delta\theta\|_{L^2}^2\big),
\qquad
\mathscr E:=\mathscr E_0+\mathscr C .
\end{equation}

\begin{lem}[Flat weight of the base energy]\label{lem:flatweight}
For divergence-free $u$ with $\int_{\T^2}u=0$ and mean-zero $\theta$, let
$a=\Qz u_2$, $b=\Qz\theta$ as in \S\ref{sec:flat}
(so $\widehat a_{k_1}=\widehat{u_2}(k_1,0)$, $\widehat b_{k_1}=\widehat\theta(k_1,0)$)
and $w_{k_1}=1+k_1^4$, and set
\begin{equation}\label{eq:flatquantities}
\mathscr E_{0,{\rm f}}:=2\pi^2\sum_{k_1\ne0}w_{k_1}\big(|\widehat a_{k_1}|^2+|\widehat b_{k_1}|^2\big),
\qquad
D_{\rm f}:=4\pi^2\nu\sum_{k_1\ne0}k_1^2\,w_{k_1}|\widehat a_{k_1}|^2 .
\end{equation}
Then the flat part of $\mathscr E_0$ is exactly $\mathscr E_{0,{\rm f}}$, and
the flat part of the dissipation
$\nu\|\pt_1u\|_{L^2}^2+\nu\|\pt_1\nabla\omega\|_{L^2}^2$ is exactly $D_{\rm f}$.
\end{lem}

\begin{proof}
By Parseval the mode $k=(k_1,0)$ contributes $4\pi^2$ times the modal densities
computed below.  At a flat mode $k=(k_1,0)$, $k_1\ne0$: incompressibility gives
$ik_1\hat u_1(k_1,0)=0$, so $\hat u_1(k_1,0)=0$ and the flat velocity is carried by
$\widehat a=\hat u_2(k_1,0)$ alone.  Moreover $\hat\omega(k_1,0)=ik_1\widehat a$, so
$|k|^2|\hat\omega|^2=k_1^4|\widehat a|^2$.  Hence the flat velocity part of
$\mathscr E_0$ is $\tfrac12(1+k_1^4)|\widehat a|^2$, and the temperature part
is $\tfrac12(1+k_1^4)|\widehat b|^2$ (as $|k|^4|\hat\theta|^2=k_1^4|\widehat b|^2$).
For the dissipation, $|\pt_1u|^2$ contributes $k_1^2|\widehat a|^2$ and
$|\pt_1\nabla\omega|^2$ contributes $k_1^2\cdot k_1^4|\widehat a|^2$, giving
$\nu k_1^2(1+k_1^4)|\widehat a|^2=\nu k_1^2w_{k_1}|\widehat a|^2$.
\end{proof}

\begin{prop}[Coercivity]\label{prop:coer}
For divergence-free $u$ with $\int_{\T^2}u=0$ and mean-zero $\theta$, and with
$\kappa\delta\le\tfrac12$ as arranged above,
\[
|\mathscr C|\le\tfrac12\mathscr E_0,\qquad\text{hence}\qquad
C_0^{-1}\|(u,\theta)\|_{H^2}^2\le\mathscr E\le C_0\|(u,\theta)\|_{H^2}^2 ,
\]
where $C_0\ge1$ is absolute. One may take $C_0=8$.
\end{prop}

\begin{proof}
$|\mathscr C|\le2\pi^2\kappa\delta\sum_{k_1\ne0} w_{k_1}(|\widehat a_{k_1}|^2+|\widehat b_{k_1}|^2)$
(as $\beta_{k_1}\le\delta$ and $2|\Real(\widehat a_{k_1}\overline{\widehat b_{k_1}})|\le|\widehat a_{k_1}|^2+|\widehat b_{k_1}|^2$), which by
Lemma~\ref{lem:flatweight} is $\le\kappa\delta\,\mathscr E_0$.  Take
$\kappa\delta\le\tfrac12$.  Then $\tfrac12\mathscr E_0\le\mathscr E\le\tfrac32\mathscr E_0$.
By Lemma~\ref{lem:ell},
$\tfrac14\|(u,\theta)\|_{H^2}^2\le\mathscr E_0\le\tfrac12\|(u,\theta)\|_{H^2}^2$,
whence $\tfrac18\|(u,\theta)\|_{H^2}^2\le\mathscr E\le\tfrac34\|(u,\theta)\|_{H^2}^2$
and $C_0=8$ is admissible.  No viscosity enters: the only input is
$\kappa\delta\le\tfrac12$, which \eqref{eq:params} guarantees for every $\nu$.
\end{proof}

\begin{prop}[Generation of the flat-temperature dissipation]\label{prop:manu}
Assume
\begin{equation}\label{eq:kappacond}
\kappa\delta\Big(\tfrac12+\tfrac1\nu\Big)\le\tfrac14 .
\end{equation}
Let $k_1\ne0$ and consider the \emph{linear} flat dynamics
\begin{equation}\label{eq:flatlin}
\pt_t\widehat a_{k_1}=-\nu k_1^2\,\widehat a_{k_1}+\widehat b_{k_1},
\qquad
\pt_t\widehat b_{k_1}=-\widehat a_{k_1},
\end{equation}
obtained from the flat system \eqref{eq:flatsysab} by passing to Fourier
variables (so that
$\pt_{11}\mapsto-k_1^2$) and discarding the nonlinear forcing $N_a,N_b$.  Writing
$\,\cdot\,|_{\rm lin}$ for a time derivative taken along \eqref{eq:flatlin},
\begin{equation}\label{eq:manu}
\frac{d}{dt}\Big[\tfrac12w_{k_1}\big(|\widehat a_{k_1}|^2+|\widehat b_{k_1}|^2\big)
-\kappa w_{k_1}\beta_{k_1}\,\Real(\widehat a_{k_1}\overline{\widehat b_{k_1}})\Big]\bigg|_{\rm lin}
\ \le\ -\tfrac34\,\nu k_1^2\,w_{k_1}|\widehat a_{k_1}|^2
\ -\ \tfrac12\,\kappa w_{k_1}\beta_{k_1}\,|\widehat b_{k_1}|^2 .
\end{equation}
Moreover, with $c_1:=\delta\min\{\nu,1/\nu\}>0$,
\begin{equation}\label{eq:manu-lower}
4\pi^2\sum_{k_1\ne0}w_{k_1}\beta_{k_1}|\widehat b_{k_1}|^2\ \ge\ c_1\|\pt_1\Qz\theta\|_{L^2}^2 .
\end{equation}
Here $c_1$ depends on $\nu$ alone, with $c_1=\nu^2/2$ for $\nu\le1$ and
$c_1=1/(2\nu)$ for $\nu>1$.  This is the only place where the hypocoercive gain
degenerates as $\nu\to0$ or $\nu\to\infty$.
\end{prop}

\begin{proof}
Base part: by \eqref{eq:flatlin},
$\tfrac{d}{dt}\tfrac12(|\widehat a_{k_1}|^2+|\widehat b_{k_1}|^2)
=-\nu k_1^2|\widehat a_{k_1}|^2
+\Real(\widehat b_{k_1}\overline{\widehat a_{k_1}})-\Real(\widehat a_{k_1}\overline{\widehat b_{k_1}})
=-\nu k_1^2|\widehat a_{k_1}|^2$ (the coupling cancels).  Cross part:
$\tfrac{d}{dt}\Real(\widehat a_{k_1}\overline{\widehat b_{k_1}})
=\Real\big((\pt_t\widehat a_{k_1})\overline{\widehat b_{k_1}}\big)
+\Real\big(\widehat a_{k_1}\,\overline{\pt_t\widehat b_{k_1}}\big)
=-\nu k_1^2\Real(\widehat a_{k_1}\overline{\widehat b_{k_1}})
+|\widehat b_{k_1}|^2-|\widehat a_{k_1}|^2$, so
\[
\begin{aligned}
\frac{d}{dt}\Big[\tfrac12w_{k_1}\big(|\widehat a_{k_1}|^2+|\widehat b_{k_1}|^2\big)
&-\kappa w_{k_1}\beta_{k_1}\Real(\widehat a_{k_1}\overline{\widehat b_{k_1}})\Big]\\
&=-\nu k_1^2w_{k_1}|\widehat a_{k_1}|^2
+\kappa\nu k_1^2w_{k_1}\beta_{k_1}\Real(\widehat a_{k_1}\overline{\widehat b_{k_1}})
+\kappa w_{k_1}\beta_{k_1}\big(|\widehat a_{k_1}|^2-|\widehat b_{k_1}|^2\big).
\end{aligned}
\]
By Young,
\[
\kappa\nu k_1^2w_{k_1}\beta_{k_1}\big|\Real(\widehat a_{k_1}\overline{\widehat b_{k_1}})\big|
\le\tfrac12\kappa w_{k_1}\beta_{k_1}|\widehat b_{k_1}|^2
+\tfrac12\kappa w_{k_1}\beta_{k_1}\,\nu^2k_1^4|\widehat a_{k_1}|^2 .
\]
Since $\beta_{k_1}\,\nu k_1^2\le\delta$ we have
$\beta_{k_1}\,\nu^2k_1^4=(\beta_{k_1}\,\nu k_1^2)\,\nu k_1^2\le\delta\,\nu k_1^2$, so
$\tfrac12\kappa w_{k_1}\beta_{k_1}\,\nu^2k_1^4|\widehat a_{k_1}|^2
\le\tfrac12\kappa\delta\,\nu k_1^2w_{k_1}|\widehat a_{k_1}|^2$.
Since $\beta_{k_1}\le\delta$ and $\nu k_1^2\ge\nu$,
$\kappa w_{k_1}\beta_{k_1}|\widehat a_{k_1}|^2\le\kappa\delta w_{k_1}|\widehat a_{k_1}|^2
\le\tfrac{\kappa\delta}{\nu}\,\nu k_1^2w_{k_1}|\widehat a_{k_1}|^2$.
Under \eqref{eq:kappacond} the two positive $|\widehat a_{k_1}|^2$ terms total
$\le\tfrac14\,\nu k_1^2w_{k_1}|\widehat a_{k_1}|^2$, leaving
$-\tfrac34\,\nu k_1^2w_{k_1}|\widehat a_{k_1}|^2
-\tfrac12\kappa w_{k_1}\beta_{k_1}|\widehat b_{k_1}|^2$.

Lower bound on the generated dissipation: for $k_1\ne0$, if
$\nu k_1^2\le1$ then $\beta_{k_1}=\delta$ and $w_{k_1}\ge1$, so
$w_{k_1}\beta_{k_1}\ge\delta\ge\delta\,\nu k_1^2$, while if $\nu k_1^2>1$ then
$\beta_{k_1}=\delta/(\nu k_1^2)$ and $w_{k_1}\ge k_1^4$, so
$w_{k_1}\beta_{k_1}\ge\tfrac{\delta}{\nu}k_1^2$.  Hence
$w_{k_1}\beta_{k_1}\ge c_1k_1^2$ with $c_1=\delta\min\{\nu,1/\nu\}$.  Since
$4\pi^2\sum_{k_1\ne0}k_1^2|\widehat b_{k_1}|^2=\|\pt_1\Qz\theta\|_{L^2}^2$ by Parseval,
$4\pi^2\sum_{k_1\ne0} w_{k_1}\beta_{k_1}|\widehat b_{k_1}|^2
\ge c_1\|\pt_1\Qz\theta\|_{L^2}^2$.
\end{proof}

\subsection{The master inequality}\label{sec:master}

\begin{thm}[Combined a priori inequality]\label{thm:master}
Let $\delta,\kappa$ be as fixed in \eqref{eq:params}, so that
\eqref{eq:kappacond} holds.  There exist $\cstar>0$, depending only on $\nu$, and
$\eps_\ast>0$, depending only on $\nu$ and $\eta$, such that any smooth
solution of \eqref{eq:NSintro} with $M(t)\le\eps\le\eps_\ast$ on a time interval
satisfies, on that interval,
\begin{equation}\label{eq:master}
\frac{d}{dt}\mathscr E+\cstar\big(\nu\,\U^2+\eta\,\Tt^2+\|\pt_1\Qz\theta\|_{L^2}^2\big)\ \le\ 0 .
\end{equation}
\end{thm}

\begin{proof}
\emph{Step 1 (base energy).}  Lemma~\ref{lem:L2} plus the top-order estimate of Theorem~\ref{thm:C4} gives
\[
\frac{d}{dt}\mathscr E_0+D\ \le\ C_4M\big(\U^2+\Tt^2+\|\pt_1\Qz\theta\|_{L^2}^2\big),
\]
where
$D:=\nu\big(\|\pt_1u\|_{L^2}^2+\|\pt_1\nabla\omega\|_{L^2}^2\big)
+\eta\big(\|\pt_2\theta\|_{L^2}^2+\|\pt_2\Delta\theta\|_{L^2}^2\big)$.
By the derivative form of Lemma~\ref{lem:ell},
$D\ge c_D(\nu\U^2+\eta\Tt^2)$ with the absolute constant $c_D=\tfrac12$, and
by Lemma~\ref{lem:flatweight} the flat part of $D$ is $D_{\rm f}$. The $\eta$-terms of $D$ carry $\pt_2$, which annihilates the flat modes
$k=(k_1,0)$, and so contribute nothing to the flat part.  Keeping half of each,
\begin{equation}\label{eq:step1}
\frac{d}{dt}\mathscr E_0+\tfrac{c_D}{2}\big(\nu\U^2+\eta\Tt^2\big)+\tfrac12D_{\rm f}
\ \le\ C_4M\big(\U^2+\Tt^2+\|\pt_1\Qz\theta\|_{L^2}^2\big).
\end{equation}

\emph{Step 2 (cross term).}  By \eqref{eq:dCdt},
$\tfrac{d}{dt}\mathscr C=\tfrac{d}{dt}\mathscr C\big|_{\rm lin}
+\tfrac{d}{dt}\mathscr C\big|_{\rm nonlin}$, the first term being the contribution
of the linear flat dynamics \eqref{eq:flatlin} and the second that of the
nonlinear fluxes.  We treat the two in turn.

\emph{The linear part.}  Recall $\mathscr E_{0,{\rm f}}$ from
\eqref{eq:flatquantities}.  Multiply \eqref{eq:manu} by $4\pi^2$ and sum over
$k_1\ne0$. By Lemma~\ref{lem:flatweight},
\begin{equation}\label{eq:sum-manu}
\frac{d}{dt}\big(\mathscr E_{0,{\rm f}}+\mathscr C\big)\Big|_{\rm lin}
\ \le\ -\tfrac34D_{\rm f}-2\pi^2\kappa\sum_{k_1\ne0}w_{k_1}\beta_{k_1}|\widehat b_{k_1}|^2 .
\end{equation}
The first line of the proof of Proposition~\ref{prop:manu} gives, for
each $k_1\ne0$,
$\tfrac{d}{dt}\tfrac12\big(|\widehat a_{k_1}|^2+|\widehat b_{k_1}|^2\big)
=-\nu k_1^2|\widehat a_{k_1}|^2$.  Multiplying by $4\pi^2w_{k_1}$ and summing,
\begin{equation}\label{eq:flatbase}
\frac{d}{dt}\mathscr E_{0,{\rm f}}\Big|_{\rm lin}
=-4\pi^2\nu\sum_{k_1\ne0}k_1^2w_{k_1}|\widehat a_{k_1}|^2=-D_{\rm f}.
\end{equation}
Subtracting the identity \eqref{eq:flatbase} from \eqref{eq:sum-manu} isolates
the cross term:
\begin{equation}\label{eq:Clin}
\frac{d}{dt}\mathscr C\Big|_{\rm lin}\ \le\ \tfrac14 D_{\rm f}
-2\pi^2\kappa\sum_{k_1\ne0}w_{k_1}\beta_{k_1}|\widehat b_{k_1}|^2
\ \le\ \tfrac14 D_{\rm f}-\tfrac{\kappa c_1}{2}\|\pt_1\Qz\theta\|_{L^2}^2 .
\end{equation}
The last inequality is \eqref{eq:manu-lower}.

\emph{The nonlinear part.}  By \eqref{eq:dCdt} and Theorem~\ref{thm:rem}, under
$M\le\eps$,
\begin{equation}\label{eq:Rbound}
\frac{d}{dt}\mathscr C\Big|_{\rm nonlin}=\mathcal R_{c,a}+\mathcal R_{c,b},
\qquad
|\mathcal R_{c,a}|+|\mathcal R_{c,b}|\le C_{\mathrm{rem}}\,\eps\big(\|\pt_1\Qz\theta\|_{L^2}\U+\U\Tt\big).
\end{equation}

\emph{Step 3 (collect and absorb).}  Since $\mathscr E=\mathscr E_0+\mathscr C$,
adding \eqref{eq:step1}, \eqref{eq:Clin} and \eqref{eq:Rbound} gives
\[
\begin{aligned}
\frac{d}{dt}\mathscr E
&+\tfrac{c_D}{2}\big(\nu\U^2+\eta\Tt^2\big)
+\tfrac14 D_{\rm f}
+\tfrac{\kappa c_1}{2}\|\pt_1\Qz\theta\|_{L^2}^2\\
&\qquad\le\ C_4\eps\big(\U^2+\Tt^2+\|\pt_1\Qz\theta\|_{L^2}^2\big)
+C_{\mathrm{rem}}\eps\big(\|\pt_1\Qz\theta\|_{L^2}\U+\U\Tt\big).
\end{aligned}
\]
By Young's inequality,
$2\|\pt_1\Qz\theta\|_{L^2}\U\le\|\pt_1\Qz\theta\|_{L^2}^2+\U^2$ and
$2\,\U\Tt\le\U^2+\Tt^2$. Together with $\U^2\le\nu^{-1}(\nu\U^2)$ and
$\Tt^2\le\eta^{-1}(\eta\Tt^2)$ this bounds the right-hand side by
\[
C_{\mathrm{abs}}\,\eps\big(\nu\U^2+\eta\Tt^2+\|\pt_1\Qz\theta\|_{L^2}^2\big),
\qquad
C_{\mathrm{abs}}:=\big(C_4+C_{\mathrm{rem}}\big)\max\{1,\nu^{-1},\eta^{-1}\} .
\]
Set $\cstar:=\tfrac12\min\{\tfrac{c_D}{2},\tfrac{\kappa c_1}{2}\}$ and
$\eps_\ast:=\cstar/C_{\mathrm{abs}}$.  For $\eps\le\eps_\ast$ the right-hand side is absorbed,
discarding the remaining nonnegative term $\tfrac14D_{\rm f}$, and \eqref{eq:master} follows.

Since $\kappa c_1/2\le\tfrac1{12}<\tfrac{c_D}{2}=\tfrac14$, the second term always
realizes the minimum, so $\cstar=\kappa c_1/4$. By \eqref{eq:params} this is
\[
\cstar=\frac{\min\{1,\nu^2\}}{8(2+\nu)} ,
\qquad
\eps_\ast=\frac{\cstar\,\min\{1,\nu,\eta\}}{C_4+C_{\mathrm{rem}}} .
\]
Thus $\cstar$ depends on $\nu$ alone, and $\eta$ enters only through
$\max\{1,\nu^{-1},\eta^{-1}\}$ in $C_{\mathrm{abs}}$.
\end{proof}

\subsection{The bootstrap}\label{sec:global}

With $C_0$ the coercivity constant of Proposition~\ref{prop:coer} and
$\eps_\ast$ as in Theorem~\ref{thm:master}, fix
\begin{equation}\label{eq:Keps}
K:=2C_0,\qquad \eps_0:=\eps_\ast/K .
\end{equation}
The next proposition is stated not for a solution of \eqref{eq:NSintro}, but for
any curve in $H^2(\T^2)$ along which the master inequality \eqref{eq:master}
holds.  It is applied in \S\ref{sec:construct} to the Galerkin trajectories,
which are trigonometric polynomials in $x$ and $C^1$ in $t$. For such curves
the regularity and continuity hypotheses below hold automatically.

\begin{prop}[Bootstrap]\label{prop:boot}
Let $0<T\le\infty$ and let $(u,\theta):[0,T)\to H^2(\T^2)$ be continuous into
$H^1(\T^2)$, with $\nabla\cdot u(t)=0$ and
$\int_{\T^2}u_1=\int_{\T^2}u_2=\int_{\T^2}\theta=0$ (cf.\ Lemma~\ref{lem:means})
for every $t$, and such that
$t\mapsto\|(u,\theta)(t)\|_{H^2}$ is continuous, $t\mapsto\mathscr E(t)$ is
locally absolutely continuous, \eqref{eq:master} holds a.e.\ on every
subinterval where $M\le\eps_\ast$, and $\|(u,\theta)(0)\|_{H^2}\le\eps_0$.  Then
\begin{equation}\label{eq:supbound}
\|(u,\theta)(t)\|_{H^2}^2\le C_0\,\mathscr E(t)\le C_0^2\|(u,\theta)(0)\|_{H^2}^2
\qquad\text{for all }t\in[0,T),
\end{equation}
and
\begin{equation}\label{eq:intbound}
\cstar\int_0^T\!\big(\nu\U^2+\eta\Tt^2+\|\pt_1\Qz\theta\|_{L^2}^2\big)dt
\le\mathscr E(0)\le C_0\|(u,\theta)(0)\|_{H^2}^2 .
\end{equation}
\end{prop}

\begin{proof}
Define
\[
T_B:=\sup\big\{T'<T:\ \sup_{0\le t\le T'}\|(u,\theta)(t)\|_{H^2}\le K\eps_0\big\}
\ >0 ,
\]
positive because $\|(u,\theta)(0)\|_{H^2}\le\eps_0<K\eps_0$ and the $H^2$ norm is
continuous.  The bounds on $[0,T_B)$ below are first derived on $[0,T']$ for arbitrary
$T'<T_B$, and the supremum over such $T'$ is then taken.  On $[0,T_B)$ we have
$M\le K\eps_0\le\eps_\ast$, so \eqref{eq:master} holds a.e.  Since $\mathscr E$
is locally absolutely continuous, $\mathscr E$ is nonincreasing there.  Hence
$\mathscr E(t)\le\mathscr E(0)\le C_0\|(u,\theta)(0)\|_{H^2}^2$ and, by
coercivity, \eqref{eq:supbound} holds on $[0,T_B)$.  In particular
$\sup_{[0,T_B)}\|(u,\theta)\|_{H^2}\le C_0\|(u,\theta)(0)\|_{H^2}\le C_0\eps_0
=\tfrac12K\eps_0<K\eps_0$, \emph{strictly} better than the defining threshold.
By continuity of $t\mapsto\|(u,\theta)(t)\|_{H^2}$ this forces $T_B=T$, so
\eqref{eq:supbound} holds on $[0,T)$. Integrating \eqref{eq:master} over
$[0,T']$, using $\mathscr E\ge0$ (Proposition~\ref{prop:coer}) and letting
$T'\uparrow T$ gives \eqref{eq:intbound}.  The integrand in
\eqref{eq:intbound} is measurable: boundedness in $H^2$ together with continuity
into $H^1$ makes $t\mapsto(u,\theta)(t)$ weakly continuous into $H^2$, and each
of $\U^2,\Tt^2,\|\pt_1\Qz\theta\|_{L^2}^2$ is a weakly lower semicontinuous
$[0,\infty]$-valued functional on $H^2$ (a supremum of partial Fourier sums), so
the integrand is lower semicontinuous in $t$. It is finite a.e.\ because
\eqref{eq:master} bounds it a.e.\ by the locally integrable
$-\mathscr E'/\cstar$.
\end{proof}

The a priori estimates required for the proof of Theorem~\ref{thm:main} are now
complete.  The solution is constructed in \S\ref{sec:construct} by a Galerkin
scheme, where the bootstrap estimate is applied uniformly to the approximations,
the limit is taken, and uniqueness is proved.

\section{Proof of Theorem~\ref{thm:main}}
\label{sec:construct}

The solution asserted in Theorem~\ref{thm:main} is constructed here, and its
uniqueness in the class \eqref{eq:class} is proved.  The scheme is the
classical Galerkin one (see, e.g.,
\cite[Ch.~3]{MB}): Proposition~\ref{prop:boot} is applied to the Galerkin
approximations uniformly in $N$ (Proposition~\ref{prop:unif}) and the bounds
pass to the limit (Proposition~\ref{prop:limit}). Uniqueness
(Proposition~\ref{prop:uniq}) uses Lemma~\ref{lem:triple}, as in
\cite[\S3.3]{ABPW}.

\subsection{The Galerkin scheme}

For $N\in\mathbb N$ let $P_N$ be the Fourier truncation and $\mathbb P$ the
Leray projection onto divergence-free fields, defined on $\T^2$ by the
Fourier multipliers
\begin{equation}\label{eq:multipliers}
\widehat{P_Nf}(k)=\hat f(k)\mathbf 1_{\{0<|k|\le N\}},\qquad
\widehat{\mathbb Pv}_i(k)=\Big(\delta_{ij}-\frac{k_ik_j}{|k|^2}\Big)\hat v_j(k)
\ \ (k\ne0),\qquad \widehat{\mathbb Pv}(0)=\hat v(0).
\end{equation}
At $k=0$, $\mathbb P=I$.  At each $k$ the symbol of $P_N$ is $0$ or $1$ and
that of $\mathbb P$ is a real symmetric idempotent matrix, so both symbols are
orthogonal projections of norm at most one.  Consequently $P_N$ and $\mathbb P$
are orthogonal projections on $L^2$, they commute with every derivative and
with the projections of Lemma~\ref{lem:proj}, and
$\|P_Nf\|_{H^s}\le\|f\|_{H^s}$, $\|\mathbb Pv\|_{H^s}\le\|v\|_{H^s}$ for every
$s$.  Define
\[
V_N:=\Big\{(v,\sigma)\in L^2(\T^2;\R^2)\times L^2(\T^2;\R):\
\widehat v(k)=\widehat\sigma(k)=0\ \text{for }|k|>N\ \text{or }k=0,\ \
k\cdot\widehat v(k)=0\ \ \forall k\Big\},
\]
a finite-dimensional real vector space, every element of which is a
real-valued trigonometric polynomial and hence smooth.  Thus $V_N$ is the
product of the divergence-free velocity subspace of $\operatorname{Range}(P_N)$
and the scalar space $\operatorname{Range}(P_N)$, and in particular $P_N$ acts as
the identity on each factor of $V_N$.  Consider on $V_N$ the system
\begin{equation}\label{eq:galerkin}
\left\{
\begin{aligned}
\pt_tu^N&=-P_N\mathbb P\big(u^N\!\cdot\!\nabla u^N\big)+\nu\pt_{11}u^N+P_N\mathbb P\big(\theta^Ne_2\big),\\
\pt_t\theta^N&=-P_N\big(u^N\!\cdot\!\nabla\theta^N\big)-u_2^N+\eta\pt_{22}\theta^N,\\
u^N(0)&=P_Nu_0,\qquad \theta^N(0)=P_N\theta_0 .
\end{aligned}\right.
\end{equation}
The pressure is eliminated by $\mathbb P$.  That the right-hand side maps
$V_N$ into $V_N$ is checked term by term.  The two terms carrying
$P_N\mathbb P$ have Fourier support in $0<|k|\le N$ and are divergence-free,
both properties being read off the symbols \eqref{eq:multipliers}.  The dissipative term $\nu\pt_{11}u^N$ needs
no projection, since differentiation neither enlarges the Fourier support of
$u^N$ nor destroys the constraint $k\cdot\widehat{u^N}(k)=0$, that is
$P_N\pt_{11}u^N=\pt_{11}u^N$ and $\mathbb P\pt_{11}u^N=\pt_{11}u^N$.  Finally
$-u_2^N$ and $\eta\pt_{22}\theta^N$ are scalars with Fourier support in
$0<|k|\le N$, hence lie in the scalar factor $\operatorname{Range}(P_N)$ of $V_N$.

\begin{rmk}[The projected buoyancy]\label{rmk:buoyancy}
It is worth recording what $\mathbb P$ does to the buoyancy force.  Since
$\widehat{\theta e_2}(k)=\big(0,\hat\theta(k)\big)^{\mathsf T}$,
\eqref{eq:multipliers} gives
\begin{equation}\label{eq:buoysymbol}
\widehat{\mathbb P(\theta e_2)}(k)
=\frac{\hat\theta(k)}{|k|^2}\begin{pmatrix}-k_1k_2\\[2pt] k_1^2\end{pmatrix},
\qquad k\ne0 .
\end{equation}
Buoyancy acts vertically, but its divergence-free part does not: away from the
two degenerate sectors the projection creates the horizontal component
$-k_1k_2\hat\theta/|k|^2$.  On the flat sector $\Sf$, where $k=(k_1,0)$,
\eqref{eq:buoysymbol} reduces to $(0,\hat\theta)$, so $\mathbb P$ acts as the
identity and the coupling reaches \eqref{eq:flatsysN} undistorted.  On the
vertical sector $\Sv$, where $k=(0,k_2)$, it vanishes altogether.  The latter
is a degeneracy of the symbol rather than of the forcing: at $k=(0,k_2)$ the
second row of $\delta_{ij}-k_ik_j/|k|^2$ is zero, so no force whatsoever
reaches $\hat u_2(0,k_2)$, and since $\pt_{11}$ also vanishes there the whole
right-hand side of \eqref{eq:galerkin} leaves $\bar u_2^N$ inert.  This is
consistent with Lemma~\ref{lem:null}(ii), which forces $\bar u_2^N\equiv0$ from
incompressibility alone.
\end{rmk}

\begin{lem}\label{lem:gal-ode}
For each $N$, \eqref{eq:galerkin} has a unique maximal solution
$(u^N,\theta^N)\in C^1([0,T_N);V_N)$. The map
$t\mapsto Q\big((u^N,\theta^N)(t)\big)$ is $C^1$ on $[0,T_N)$ for every continuous
quadratic form $Q$ on $V_N$ --- in particular for $\|\cdot\|_{H^2}^2$ and for the
energies $\mathscr C$ of \eqref{eq:crossdef} and $\mathscr E_0,\mathscr E$ of \eqref{eq:energy} --- so
$t\mapsto\|(u^N,\theta^N)(t)\|_{H^2}$ is continuous.  If $T_N<\infty$ then
$\limsup_{t\uparrow T_N}\|(u^N,\theta^N)(t)\|_{H^2}=\infty$.
\end{lem}

\begin{proof}
On the finite-dimensional space $V_N$ all norms are equivalent and the
right-hand side of \eqref{eq:galerkin} is a polynomial map $V_N\to V_N$ whose
terms are linear and quadratic, hence locally Lipschitz.  The Picard--Lindel\"of theorem gives
a unique maximal $C^1$ solution, together with the alternative that a finite
$T_N$ forces the trajectory to leave every compact subset of $V_N$, which by
equivalence of norms is the stated blow-up.  Finally a continuous quadratic form
on the finite-dimensional space $V_N$ is smooth, hence $C^1$ along a $C^1$ curve. For $\mathscr C$ note that only the finitely many modes $|k_1|\le N$ contribute.
\end{proof}

\begin{lem}[Transfer of the estimates]\label{lem:transfer}
Lemmas~\ref{lem:null}, \ref{lem:C4id}, \ref{lem:L2}, \ref{lem:flatweight},
Propositions~\ref{prop:J1}, \ref{prop:J2}, \ref{prop:coer} and
Theorems~\ref{thm:C4}, \ref{thm:rem}, \ref{thm:master} hold with
$(u,\theta)$ replaced by $(u^N,\theta^N)$. The mean constraints of
Lemma~\ref{lem:means} hold identically on $V_N$, and
Proposition~\ref{prop:manu}, being a statement about the linear modal system
\eqref{eq:flatlin} alone, applies unchanged.
Corollary~\ref{cor:flat} holds in the truncated form
\begin{equation}\label{eq:flatsysN}
\pt_ta^N=\nu\pt_{11}a^N+b^N+N_a^N,\qquad
\pt_tb^N=-a^N+N_b^N,
\end{equation}
with $a^N=\Qz u_2^N$, $b^N=\Qz\theta^N$ and
$N_a^N=-P_N\pt_1\Qz(u_1^{N\perp}u_2^{N\perp})$,
$N_b^N=-P_N\pt_1\Qz(u_1^{N\perp}\theta^{N\perp})$.
\end{lem}

\begin{proof}
\emph{Structure.}  Every element of $V_N$ is divergence-free with vanishing
mean, so Lemma~\ref{lem:null} applies to $(u^N,\theta^N)(t)$ for every $t$,
Lemma~\ref{lem:proj} records properties of the projections themselves, and
the mean constraints of Lemma~\ref{lem:means} hold by the definition of
$V_N$. In particular the null
structure $\Qz\tilde u_1^N=0$, $\bar u_2^N=0$ is available.  These are pointwise
Fourier statements and involve no truncation.  Part~(iv) of
Lemma~\ref{lem:null} plays no role in the transfer, the pressure having been
eliminated from \eqref{eq:galerkin} by $\mathbb P$.

\emph{Estimates obtained by testing.}  Lemmas~\ref{lem:C4id}, \ref{lem:L2} and
their consequences (Propositions~\ref{prop:J1}, \ref{prop:J2},
Theorem~\ref{thm:C4}) are obtained by testing the equations against
$\pt^\alpha u^N$, $\pt^\alpha\theta^N$, or against $\pt_k\omega^N$ where
$\omega^N=\pt_1u_2^N-\pt_2u_1^N$.  All such test functions belong to the
corresponding velocity or scalar factor of $V_N$, the velocity test functions
being divergence-free whenever required, so, $P_N$ and $\mathbb P$ being orthogonal
projections acting as the identity on $V_N$,
\[
\int_{\T^2}P_N\mathbb PF\cdot\pt^\alpha u^N=\int_{\T^2}F\cdot\pt^\alpha u^N .
\]
For the vorticity form one uses in addition
$\mathrm{curl}\circ\mathbb P=\mathrm{curl}$,
$\mathrm{curl}\circ P_N=P_N\circ\mathrm{curl}$, the two-dimensional identity
$\mathrm{curl}(v\cdot\nabla v)=v\cdot\nabla\,\mathrm{curl}\,v$ for
divergence-free $v$ (the discarded term carries the factor $\nabla\cdot v=0$,
so no commutator survives), and $P_N\pt_1\theta^N=\pt_1\theta^N$. These give
$\pt_t\omega^N=-P_N(u^N\!\cdot\!\nabla\omega^N)+\nu\pt_{11}\omega^N+\pt_1\theta^N$. The truncation then drops against $\pt_k\omega^N$ as above.  The resulting
identities are exactly those of \S\ref{sec:C4}, and the estimates of
\S\ref{sec:C4} are consequences of Lemmas~\ref{lem:avg}, \ref{lem:linf},
\ref{lem:sob1d}, \ref{lem:triple} and the null structure, hence apply verbatim.

\emph{The flat system.}  Applying $\Qz$ to \eqref{eq:galerkin} and using
$\Qz\pt_{22}=0$ together with Lemma~\ref{lem:null} gives \eqref{eq:flatsysN}.
Here one uses throughout that at a flat mode $k=(k_1,0)$ with $k_1\ne0$ the
Leray symbol in \eqref{eq:multipliers} reduces to $\mathrm{diag}(0,1)$, so $\mathbb P$
leaves the second component unchanged and, for every vector field $F$,
$\Qz\big(P_N\mathbb PF\big)_2=\Qz\big(P_NF\big)_2$, the zero mode contributing
to neither side because $P_N$ annihilates it. This applies to the
advection term, whose second component produces $N_a^N$, as well as to the
buoyancy term.  The coupling term $-u_2^N$ of the temperature equation carries
no projection and contributes $-a^N$ directly.
Unlike in the estimates obtained by testing, the truncation does \emph{not}
drop from \eqref{eq:flatsysN}: the fluxes
$\Qz(u_1^{N\perp}u_2^{N\perp})$ and $\Qz(u_1^{N\perp}\theta^{N\perp})$ are
products, hence have Fourier support out to $|k_1|\le2N$, whereas $a^N,b^N$ are
supported in $|k_1|\le N$.

\emph{The remainders.}  The truncation in \eqref{eq:flatsysN} is nevertheless
inert where it is used.  In \eqref{eq:remdef} the coefficients
$\widehat{N_a}_{k_1}$ and $\widehat{N_b}_{k_1}$ are paired against
$\widehat b_{k_1}$ and $\widehat a_{k_1}$, which vanish for $|k_1|>N$. Hence
$\mathcal R_{c,a}$ and $\mathcal R_{c,b}$ are unchanged by $P_N$.  In the proof
of Theorem~\ref{thm:rem} the modal sums are then sub-sums of the untruncated
ones, over which the Cauchy--Schwarz and multiplier bounds hold a fortiori.  Of the
remaining ingredients, Lemma~\ref{lem:mult} is a statement about the weights
alone.  Lemmas~\ref{lem:q} and \ref{lem:r} use, beyond inequalities valid for
arbitrary functions on $\T^2$, only the null structure of
Lemma~\ref{lem:null} and the mean constraints, both available on $V_N$ by the
first paragraph.  Lemma~\ref{lem:flatweight} and Proposition~\ref{prop:coer}
require no transfer at all, the first being an algebraic identity and the
second an inequality, each valid for every divergence-free mean-zero pair and
so applicable to $(u^N,\theta^N)$ directly.  Proposition~\ref{prop:manu}
concerns \eqref{eq:flatlin} alone.
Theorem~\ref{thm:master} then follows by assembling these exactly as in
\S\ref{sec:assembly}.
\end{proof}

\subsection{Uniform bounds and passage to the limit}

\begin{prop}[Uniform global bounds]\label{prop:unif}
Let $K$ and $\eps_0$ be as in \eqref{eq:Keps} and let
$(u_0,\theta_0)$ satisfy the hypotheses of Theorem~\ref{thm:main}.  Then
$T_N=\infty$ for every $N$, and
\begin{equation}\label{eq:unifN}
\sup_{t\ge0}\|(u^N,\theta^N)(t)\|_{H^2}\le C_0\|(u_0,\theta_0)\|_{H^2},
\end{equation}
\begin{equation}\label{eq:unifN2}
\cstar\!\int_0^\infty\!\!\big(\nu\|\pt_1u^N\|_{H^2}^2+\eta\|\pt_2\theta^N\|_{H^2}^2
+\|\pt_1\Qz\theta^N\|_{L^2}^2\big)dt\ \le\ C_0\|(u_0,\theta_0)\|_{H^2}^2 ,
\end{equation}
with $C_0,\cstar$ as in Proposition~\ref{prop:coer} and Theorem~\ref{thm:master}.
Both bounds are independent of $N$.
\end{prop}

\begin{proof}
Since $P_N$ is a contraction on $H^2$ and preserves the constraints, the
truncated data lie in $V_N$ and obey
$\|(u^N,\theta^N)(0)\|_{H^2}\le\|(u_0,\theta_0)\|_{H^2}\le\eps_0<K\eps_0$.  By
Lemma~\ref{lem:transfer}, Theorem~\ref{thm:master} applies to
$(u^N,\theta^N)$. No approximation step is needed here, because
$(u^N,\theta^N)$ is a trigonometric polynomial in $x$ and $C^1$ in $t$, hence a
classical solution of the transferred system.  All hypotheses of
Proposition~\ref{prop:boot} therefore hold on $[0,T_N)$.  Continuity into
$H^1$, continuity of $t\mapsto\|(u^N,\theta^N)(t)\|_{H^2}$ and local absolute
continuity of $\mathscr E$ (indeed $\mathscr E$ is $C^1$) come from
Lemma~\ref{lem:gal-ode}.  The constraints $\nabla\cdot u^N=0$ and the three
vanishing means hold by the definition of $V_N$.  The master inequality
\eqref{eq:master} holds a.e.\ where $M\le\eps_\ast$, by
Lemma~\ref{lem:transfer} and Theorem~\ref{thm:master}.  The data are small as
just checked.  Hence \eqref{eq:supbound} bounds
$\|(u^N,\theta^N)\|_{H^2}$ by $C_0\|(u_0,\theta_0)\|_{H^2}\le C_0\eps_0$ on
$[0,T_N)$, so the blow-up alternative of Lemma~\ref{lem:gal-ode} forces
$T_N=\infty$.  Taking square roots in \eqref{eq:supbound} gives
\eqref{eq:unifN}, while \eqref{eq:intbound} gives \eqref{eq:unifN2}.  Both
conclusions are stated by Proposition~\ref{prop:boot} in terms of the truncated
initial data, and are converted to the stated form by
$\|(u^N,\theta^N)(0)\|_{H^2}\le\|(u_0,\theta_0)\|_{H^2}$.
\end{proof}

\begin{prop}[Convergence]\label{prop:limit}
There exist $(u,\theta)$ and a subsequence of $(u^N,\theta^N)$, still denoted
$(u^N,\theta^N)$, such that
\[
(u,\theta)\in L^\infty(0,\infty;H^2(\T^2))\cap C([0,\infty);H^s(\T^2))
\quad\text{for every }s<2,
\]
$\pt_1u,\pt_2\theta\in L^2(0,\infty;H^2)$, $\pt_t(u,\theta)\in L^\infty(0,\infty;L^2)$,
and $(u^N,\theta^N)\to(u,\theta)$ in $C([0,T];H^s)$ for every $T<\infty$ and
$s<2$ and weakly-$*$ in $L^\infty(0,\infty;H^2)$.  The pair $(u,\theta)$, with
the pressure recovered by
\begin{equation}\label{eq:pressure}
\nabla p:=(I-\mathbb P)\big(\theta e_2-u\cdot\nabla u\big),
\end{equation}
solves \eqref{eq:NSintro}
with data $(u_0,\theta_0)$ --- each equation holding in $L^2(\T^2)$ for a.e.\
$t$, every term lying in $L^\infty(0,\infty;L^2)$ --- and satisfies the bounds
obtained from \eqref{eq:unifN}--\eqref{eq:unifN2} by replacing
$(u^N,\theta^N)$ with $(u,\theta)$. In particular it satisfies
\eqref{eq:V0}--\eqref{eq:V2}.
\end{prop}

\begin{proof}
\emph{Compactness.}  By \eqref{eq:unifN}, $(u^N,\theta^N)$ is bounded in
$L^\infty(0,\infty;H^2)$.  For the time derivative, $P_N$ and $\mathbb P$ are
$L^2$-contractions and, by Lemma~\ref{lem:linf},
\[
\|u^N\!\cdot\!\nabla u^N\|_{L^2}\le\|u^N\|_{L^\infty}\|\nabla u^N\|_{L^2}
\le(2\pi)^{-1}\sqrt S\,\|(u^N,\theta^N)\|_{H^2}^2 ,
\]
and similarly for $u^N\!\cdot\!\nabla\theta^N$. The remaining terms
$\nu\pt_{11}u^N$, $\eta\pt_{22}\theta^N$, $\theta^Ne_2$ and $u_2^N$ are bounded
in $L^2$ by $\max\{1,\nu,\eta\}\,\|(u^N,\theta^N)\|_{H^2}$.  Hence
$\pt_t(u^N,\theta^N)$ is bounded in $L^\infty(0,\infty;L^2)$.  For
$0\le s<2$ the embedding $H^2(\T^2)\hookrightarrow H^s(\T^2)$ is compact and
$H^s(\T^2)\hookrightarrow L^2(\T^2)$ is continuous, so
the Aubin--Lions--Simon lemma gives, on each $[0,T]$, relative
compactness in $C([0,T];H^s)$. A diagonal extraction over $T\in\mathbb N$ and
$s\uparrow2$ produces one subsequence valid for all $T$ and all $s\in[0,2)$,
and for $s<0$ the same convergence follows from
$L^2(\T^2)\hookrightarrow H^s(\T^2)$.  The
uniform bounds give, after a further extraction and by the Banach--Alaoglu
theorem, a weak-$*$ limit in
$L^\infty(0,\infty;H^2)$ and weak limits of $\pt_1u^N,\pt_2\theta^N$ in
$L^2(0,\infty;H^2)$.  Each of these limits is determined as a distribution by
the convergence in $C([0,T];H^s)$, hence equals $(u,\theta)$, $\pt_1u$ and
$\pt_2\theta$ respectively.

\emph{The limit equation.}  Since $\nabla\cdot u^N=0$ we may write the
nonlinearities in divergence form,
$u^N\!\cdot\!\nabla u^N=\nabla\cdot(u^N\otimes u^N)$ and
$u^N\!\cdot\!\nabla\theta^N=\nabla\cdot(u^N\theta^N)$.  Fix $s\in(1,2)$. Then
$H^s(\T^2)$ is a Banach algebra, so $u^N\otimes u^N\to u\otimes u$ and
$u^N\theta^N\to u\theta$ in $C([0,T];H^s)$, whence the divergences converge in
$C([0,T];H^{s-1})$.  Moreover, for $F$ with $\widehat F(0)=0$, $P_NF^N\to F$ in $C([0,T];H^{s-1})$
whenever $F^N\to F$ there, by the splitting
$\|P_N(F^N-F)\|+\|P_NF-F\|$: the first term is controlled by the convergence of
$F^N$, and the second tends to zero uniformly because $F([0,T])$ is compact in
$H^{s-1}$ and $P_N\to I$ uniformly on compact subsets of the mean-zero
subspace.  The limit inherits $\nabla\cdot u=0$ and the
vanishing of all three means, both being closed conditions preserved under the
convergence.  Consequently every $F$ occurring here has zero mean: the
temperature flux $u\cdot\nabla\theta$ is a divergence, the velocity flux is
$\mathbb P$ applied to one, the buoyancy term is $\mathbb P(\theta e_2)$ with
$\int_{\T^2}\theta=0$, and $\mathbb P$ leaves the zero mode unchanged.
Passing to the limit in \eqref{eq:galerkin} gives
\[
\pt_tu+\mathbb P\big(u\cdot\nabla u\big)=\nu\pt_{11}u+\mathbb P\big(\theta e_2\big),
\qquad
\pt_t\theta+u\cdot\nabla\theta+u_2=\eta\pt_{22}\theta ,
\]
first in the sense of distributions on $(0,\infty)\times\T^2$.  Indeed the
nonlinear terms converge in $C([0,T];H^{s-1})$ as just shown,
the buoyancy term is covered by the same splitting with
$F^N=\mathbb P(\theta^Ne_2)$ and $F=\mathbb P(\theta e_2)$, for which
$F^N\to F$ in $C([0,T];H^{s-1})$ by the boundedness of $\mathbb P$, and each of the
remaining terms $\pt_t(u^N,\theta^N)$, $\nu\pt_{11}u^N$, $\eta\pt_{22}\theta^N$
and $u_2^N$ is the image of $(u^N,\theta^N)$ under a continuous linear map on
$\mathcal D'$ that does not depend on $N$, hence converges in $\mathcal D'$ to
the image of $(u,\theta)$ under that same map.
With $\nabla p$ as in \eqref{eq:pressure} --- a gradient by definition of
$\mathbb P$ --- the first equation becomes
the velocity equation of \eqref{eq:NSintro}.  Every term of the two equations other than
$\pt_t(u,\theta)$ and $\nabla p$ lies in $L^\infty(0,\infty;L^2)$: the linear ones because
$(u,\theta)\in L^\infty(0,\infty;H^2)$, and the nonlinear ones because
$u\cdot\nabla u=\nabla\cdot(u\otimes u)$ and $u\cdot\nabla\theta=\nabla\cdot(u\theta)$
with $u\otimes u,\,u\theta\in L^\infty(0,\infty;H^2)$ by the algebra property of
$H^2(\T^2)$, so that their divergences lie in $L^\infty(0,\infty;H^1)$.  Then
$\nabla p\in L^\infty(0,\infty;L^2)$ by \eqref{eq:pressure}, $I-\mathbb P$
being an $L^2$-contraction, and $\pt_t(u,\theta)\in L^\infty(0,\infty;L^2)$ as
the sum of the remaining terms.  Since every term now lies in
$L^\infty(0,\infty;L^2)$, the two distributional identities are identities in
$L^2(\T^2)$ for a.e.\ $t$.  The initial data is attained because
$P_N(u_0,\theta_0)\to(u_0,\theta_0)$ in $H^2$ and the convergence holds in
$C([0,T];H^s)$.

\emph{The bounds.}  Fix $t\ge0$.  The sequence $(u^N,\theta^N)(t)$ is bounded in
$H^2$ by \eqref{eq:unifN} --- a genuine supremum, each $(u^N,\theta^N)$ being a
$C^1$ trajectory --- so every subsequence has a further subsequence converging
weakly in $H^2$. Since $(u^N,\theta^N)(t)\to(u,\theta)(t)$ strongly in $H^s$ at
\emph{every} $t$, each such weak limit equals $(u,\theta)(t)$.  Hence
$(u^N,\theta^N)(t)\rightharpoonup(u,\theta)(t)$ in $H^2$ for every $t$, and weak
lower semicontinuity of the norm gives $(u,\theta)(t)\in H^2$ with
$\|(u,\theta)(t)\|_{H^2}\le C_0\|(u_0,\theta_0)\|_{H^2}$ for every $t\ge0$:
this is \eqref{eq:V0}.  For the two integral bounds, the
triple $(\pt_1u^N,\pt_2\theta^N,\pt_1\Qz\theta^N)$ is bounded in
$L^2\big(0,\infty;H^2\times H^2\times L^2\big)$ by \eqref{eq:unifN2}, and the
convergence in $C([0,T];H^s)$ identifies each of its weak limits as
$(\pt_1u,\pt_2\theta,\pt_1\Qz\theta)$, so the sequence converges weakly in that
space.  Since $\nu$ and $\eta$ are positive, the left-hand side of
\eqref{eq:unifN2} is $\cstar$ times the squared norm of an equivalent Hilbert
structure on the same space, hence weakly lower semicontinuous, and
\eqref{eq:unifN2} passes to the limit.  Discarding nonnegative terms then gives
\eqref{eq:V1} and \eqref{eq:V2}, both with $C=C_0/\cstar$.
\end{proof}

\subsection{Uniqueness}

\begin{prop}[Uniqueness]\label{prop:uniq}
Let $T>0$ and let $(u^{(1)},\theta^{(1)})$, $(u^{(2)},\theta^{(2)})$ solve
\eqref{eq:NSintro} on $[0,T]$ with the same data, both belonging to
$L^\infty(0,T;H^2)$ with $\pt_t(u^{(i)},\theta^{(i)})\in L^2(0,T;L^2)$.  Then
they coincide on $[0,T]$.  In particular the solution of
Proposition~\ref{prop:limit} is the unique one in this class.
\end{prop}

\begin{proof}
Write $u^\ast=u^{(1)}-u^{(2)}$, $\theta^\ast=\theta^{(1)}-\theta^{(2)}$,
$p^\ast=p^{(1)}-p^{(2)}$, so that
\[
\left\{
\begin{aligned}
\pt_tu^\ast+u^{(2)}\!\cdot\!\nabla u^\ast+u^\ast\!\cdot\!\nabla u^{(1)}+\nabla p^\ast
&=\nu\pt_{11}u^\ast+\theta^\ast e_2,\\
\pt_t\theta^\ast+u^{(2)}\!\cdot\!\nabla\theta^\ast+u^\ast\!\cdot\!\nabla\theta^{(1)}+u_2^\ast
&=\eta\pt_{22}\theta^\ast,
\end{aligned}\right.
\]
with $\nabla\cdot u^\ast=0$ and $(u^\ast,\theta^\ast)(0)=0$.  The hypotheses
give $(u^\ast,\theta^\ast)\in L^\infty(0,T;H^2)\cap H^1(0,T;L^2)$, so
$t\mapsto\|(u^\ast,\theta^\ast)(t)\|_{L^2}^2$ is absolutely continuous on
$[0,T]$, with derivative $2\langle\pt_t(u^\ast,\theta^\ast),(u^\ast,\theta^\ast)\rangle$,
and $(u^\ast,\theta^\ast)\in C([0,T];L^2)$, so the initial condition is
meaningful.  Moreover $u^{(2)}\in L^\infty$ by
$H^2(\T^2)\hookrightarrow L^\infty$, so every integral below is absolutely
convergent, and each $\nabla p^{(i)}$, being determined by the equation as
$-\pt_tu^{(i)}-u^{(i)}\!\cdot\!\nabla u^{(i)}+\nu\pt_{11}u^{(i)}+\theta^{(i)}e_2$,
lies in $L^2(0,T;L^2)$.

Testing with $(u^\ast,\theta^\ast)$: the transport terms vanish, since
$\int_{\T^2}(u^{(2)}\!\cdot\!\nabla u^\ast)\cdot u^\ast
=\tfrac12\int_{\T^2}u^{(2)}\!\cdot\!\nabla|u^\ast|^2=0$ by
$\nabla\cdot u^{(2)}=0$, periodicity and $u^{(2)}|u^\ast|^2\in L^1$, and
likewise for $\theta^\ast$. The pressure term vanishes by
$\nabla\cdot u^\ast=0$, and the two coupling terms cancel,
$\int_{\T^2}\theta^\ast u_2^\ast-\int_{\T^2}u_2^\ast\theta^\ast=0$, exactly as
in Lemma~\ref{lem:L2}.  Hence
\begin{equation}\label{eq:diffL2}
\tfrac12\tfrac{d}{dt}\|(u^\ast,\theta^\ast)\|_{L^2}^2
+\nu\|\pt_1u^\ast\|_{L^2}^2+\eta\|\pt_2\theta^\ast\|_{L^2}^2
=I_1+I_2 ,
\end{equation}
\[
I_1:=-\int_{\T^2}\big(u^\ast\!\cdot\!\nabla u^{(1)}\big)\cdot u^\ast,
\qquad
I_2:=-\int_{\T^2}\big(u^\ast\!\cdot\!\nabla\theta^{(1)}\big)\,\theta^\ast .
\]

For $I_1$ apply Lemma~\ref{lem:triple} with the assignment
$(f,g,h)=(u^\ast,\nabla u^{(1)},u^\ast)$, so that the horizontal derivative
falls on the dissipated factor $u^\ast$ and the vertical derivative on
$\nabla u^{(1)}$:
\[
|I_1|\le C\,\|u^\ast\|_{L^2}^{1/2}\big(\|u^\ast\|_{L^2}+\|\pt_1u^\ast\|_{L^2}\big)^{1/2}
\underbrace{\|\nabla u^{(1)}\|_{L^2}^{1/2}\big(\|\nabla u^{(1)}\|_{L^2}+\|\pt_2\nabla u^{(1)}\|_{L^2}\big)^{1/2}}_{\le\,\sqrt2\,\|u^{(1)}\|_{H^2}} \|u^\ast\|_{L^2}.
\]
Using $(x+y)^{1/2}\le x^{1/2}+y^{1/2}$ and Young's inequality with the
conjugate pair $(4,\tfrac43)$ on
$\|u^\ast\|_{L^2}^{3/2}\|\pt_1u^\ast\|_{L^2}^{1/2}$,
\[
|I_1|\le C_1\|u^\ast\|_{L^2}^2+\tfrac{\nu}{2}\|\pt_1u^\ast\|_{L^2}^2,
\qquad C_1=C_1\big(\nu,\textstyle\operatorname*{ess\,sup}_t\|u^{(1)}\|_{H^2}\big).
\]

For $I_2$ take $(f,g,h)=(\nabla\theta^{(1)},\theta^\ast,u^\ast)$, so that the
horizontal derivative falls on $\nabla\theta^{(1)}$ and the vertical derivative
on the dissipated factor $\theta^\ast$:
\[
|I_2|\le C\underbrace{\|\nabla\theta^{(1)}\|_{L^2}^{1/2}\big(\|\nabla\theta^{(1)}\|_{L^2}+\|\pt_1\nabla\theta^{(1)}\|_{L^2}\big)^{1/2}}_{\le\,\sqrt2\,\|\theta^{(1)}\|_{H^2}}
\|\theta^\ast\|_{L^2}^{1/2}\big(\|\theta^\ast\|_{L^2}+\|\pt_2\theta^\ast\|_{L^2}\big)^{1/2}
\|u^\ast\|_{L^2}.
\]
Young with $(4,\tfrac43)$ on $\|\pt_2\theta^\ast\|_{L^2}^{1/2}$, followed by
Young with $(3,\tfrac32)$ on the resulting
$\|\theta^\ast\|_{L^2}^{2/3}\|u^\ast\|_{L^2}^{4/3}$, gives
\[
|I_2|\le C_2\|(u^\ast,\theta^\ast)\|_{L^2}^2+\tfrac{\eta}{2}\|\pt_2\theta^\ast\|_{L^2}^2,
\qquad C_2=C_2\big(\eta,\textstyle\operatorname*{ess\,sup}_t\|\theta^{(1)}\|_{H^2}\big).
\]

Inserting both bounds into \eqref{eq:diffL2} and absorbing,
\[
\frac{d}{dt}\|(u^\ast,\theta^\ast)\|_{L^2}^2
+\nu\|\pt_1u^\ast\|_{L^2}^2+\eta\|\pt_2\theta^\ast\|_{L^2}^2
\ \le\ 2(C_1+C_2)\,\|(u^\ast,\theta^\ast)\|_{L^2}^2 .
\]
Since $\|(u^\ast,\theta^\ast)(0)\|_{L^2}=0$, Gr\"onwall's inequality gives
$(u^\ast,\theta^\ast)\equiv0$ on $[0,T]$.
\end{proof}

\subsection{Conclusion of the proof}\label{sec:mainproof}

\begin{proof}[Proof of Theorem~\ref{thm:main}]
Let $(u_0,\theta_0)$ satisfy the hypotheses, with $K$ and $\eps_0$ as in
\eqref{eq:Keps}.  By Proposition~\ref{prop:unif} every Galerkin solution is
global and satisfies \eqref{eq:unifN}--\eqref{eq:unifN2} uniformly in $N$.  By
Proposition~\ref{prop:limit} there is a limit $(u,\theta)$, lying in the class
\eqref{eq:class}, which solves \eqref{eq:NSintro} with data $(u_0,\theta_0)$,
is global, and satisfies the corresponding bounds. These are precisely the
three estimates \eqref{eq:V0}--\eqref{eq:V2} of the theorem.  Uniqueness in \eqref{eq:class} is
Proposition~\ref{prop:uniq}: a member of \eqref{eq:class} lies in
$L^\infty(0,T;H^2)$ with $\pt_t(u,\theta)\in L^2(0,T;L^2)$ for every finite
$T$, which is that proposition's hypothesis.

As for the constants, \eqref{eq:V1} and \eqref{eq:V2} hold with
$C=C_0/\cstar$.  Since $C_0$ is absolute and $\cstar$ depends on $\nu$ alone
(Theorem~\ref{thm:master}), so does $C$. Explicitly
$C=64(2+\nu)/\min\{1,\nu^2\}$ for the admissible choice $C_0=8$.  The uniform
bound \eqref{eq:V0} carries the absolute constant $C_0$, and $\eta$ enters the
conclusion only through $\eps_0=\eps_\ast/(2C_0)$.
\end{proof}

\begin{rmk}\label{rmk:selfcontained}
The condition $\pt_t(u,\theta)\in L^\infty(0,\infty;L^2)$ in \eqref{eq:class}
is not a restriction: for any $(u,\theta)\in L^\infty(0,\infty;H^2)$ solving
\eqref{eq:NSintro}, applying $\mathbb P$ to the velocity equation gives
$\pt_tu=\nu\pt_{11}u+\mathbb P(\theta e_2-u\cdot\nabla u)$, whose right-hand
side lies in $L^\infty(0,\infty;L^2)$, and likewise for $\pt_t\theta$.
Continuity into the full $H^2$ topology is neither established nor needed.
Finally, no lower bound on $\nu$ or $\eta$ is used in this section: the
operators $-\nu\pt_{11}$ and $-\eta\pt_{22}$ are nonnegative and enter with a
favourable sign.
\end{rmk}

\section*{Acknowledgments}
J.~Wu was partially supported by the National Science Foundation of the United
States (Grant No.~DMS-2104682 and DMS-2309748).  X.~Zheng was partially
supported by NSF grant DMS-2309747.


\begin{thebibliography}{99}
\bibitem{ACW10} D.~Adhikari, C.~Cao, J.~Wu,
\emph{The 2D Boussinesq equations with vertical viscosity and vertical
diffusivity}, J.~Differential Equations \textbf{249} (2010), 1078--1088.
\bibitem{ACW11} D.~Adhikari, C.~Cao, J.~Wu,
\emph{Global regularity results for the 2D Boussinesq equations with vertical
dissipation}, J.~Differential Equations \textbf{251} (2011), 1637--1655.
\bibitem{ABPW} D.~Adhikari, O.~Ben Said, U.~R.~Pandey, J.~Wu,
\emph{Stability and large-time behavior for the 2D Boussineq system with
horizontal dissipation and vertical thermal diffusion},
NoDEA Nonlinear Differential Equations Appl.\ \textbf{29} (2022), no.~4,
Paper No.~42, 43~pp.
\bibitem{CW} C.~Cao, J.~Wu,
\emph{Global regularity for the two-dimensional anisotropic Boussinesq equations
with vertical dissipation}, Arch.\ Ration.\ Mech.\ Anal.\ \textbf{208} (2013),
985--1004.
\bibitem{DWXZ} B.~Dong, J.~Wu, X.~Xu, N.~Zhu,
\emph{Stability and exponential decay for the 2D anisotropic Boussinesq equations
with horizontal dissipation}, Calc.\ Var.\ Partial Differential Equations
\textbf{60} (2021), no.~3, Paper No.~116.
\bibitem{LT} J.~Li, E.~S.~Titi,
\emph{Global well-posedness of the 2D Boussinesq equations with vertical
dissipation}, Arch.\ Ration.\ Mech.\ Anal.\ \textbf{220} (2016), 983--1001.
\bibitem{MB} A.~Majda, A.~Bertozzi,
\emph{Vorticity and Incompressible Flow}, Cambridge University Press, 2002.
\bibitem{Majda03} A.~Majda,
\emph{Introduction to PDEs and Waves for the Atmosphere and Ocean},
Courant Lecture Notes in Mathematics \textbf{9}, American Mathematical
Society and Courant Institute of Mathematical Sciences, 2003.
\bibitem{Ped} J.~Pedlosky,
\emph{Geophysical Fluid Dynamics}, Springer-Verlag, New York, 1987.
\bibitem{LLT} A.~Larios, E.~Lunasin, E.~S.~Titi,
\emph{Global well-posedness for the 2D Boussinesq system with anisotropic
viscosity and without heat diffusion}, J.~Differential Equations \textbf{255}
(2013), 2636--2654.
\bibitem{DP} R.~Danchin, M.~Paicu,
\emph{Global existence results for the anisotropic Boussinesq system in
dimension two}, Math.\ Models Methods Appl.\ Sci.\ \textbf{21} (2011), 421--457.
\bibitem{Doe} C.~R.~Doering, J.~Wu, K.~Zhao, X.~Zheng,
\emph{Long time behavior of the two-dimensional Boussinesq equations without
buoyancy diffusion}, Phys.\ D \textbf{376/377} (2018), 144--159.
\bibitem{TWZZ} L.~Tao, J.~Wu, K.~Zhao, X.~Zheng,
\emph{Stability near hydrostatic equilibrium to the 2D Boussinesq equations
without thermal diffusion}, Arch.\ Ration.\ Mech.\ Anal.\ \textbf{237} (2020),
585--630.
\bibitem{Chae} D.~Chae,
\emph{Global regularity for the 2D Boussinesq equations with partial viscosity
terms}, Adv.\ Math.\ \textbf{203} (2006), 497--513.
\bibitem{HL} T.~Y.~Hou, C.~Li,
\emph{Global well-posedness of the viscous Boussinesq equations},
Discrete Contin.\ Dyn.\ Syst.\ \textbf{12} (2005), 1--12.
\bibitem{HKR} T.~Hmidi, S.~Keraani, F.~Rousset,
\emph{Global well-posedness for a Boussinesq--Navier--Stokes system with critical
dissipation}, J.~Differential Equations \textbf{249} (2010), 2147--2174.
\bibitem{BPW} O.~Ben Said, U.~R.~Pandey, J.~Wu,
\emph{The stabilizing effect of the temperature on buoyancy-driven fluids},
Indiana Univ.\ Math.\ J.\ \textbf{71} (2022), no.~6, 2605--2645.
\bibitem{LWZ} S.~Lai, J.~Wu, J.~Zhong,
\emph{Stability and large-time behavior of the 2D Boussinesq equations with partial
dissipation}, J.~Differential Equations \textbf{271} (2021), 764--796.
\bibitem{JLWW} R.~Ji, D.~Li, Y.~Wei, J.~Wu,
\emph{Stability of hydrostatic equilibrium to the 2D Boussinesq systems with partial
dissipation}, Appl.\ Math.\ Lett.\ \textbf{98} (2019), 392--397.
\end{thebibliography}
\end{document}